\documentclass{article}

\usepackage[english]{babel}
\usepackage[utf8]{inputenc} 
\usepackage[T1]{fontenc}
\usepackage{lmodern}

\usepackage{amsmath,amssymb,amsfonts,amsthm}
\usepackage{mathtools}
\usepackage{microtype}
\usepackage{graphicx}
\usepackage{float} 

\usepackage{empheq}
\usepackage{tensor}

\usepackage{array}
\usepackage{multirow}
\usepackage{booktabs}
\usepackage{subcaption}

\usepackage{algorithm}
\usepackage{algorithmic}

\usepackage[numbers]{natbib}
\usepackage{url}
\usepackage{xcolor}
\usepackage{textcomp}

\usepackage{tikz}
\usetikzlibrary{arrows.meta}

\definecolor{myNewColorA}{RGB}{0,92,170}
\definecolor{myNewColorB}{RGB}{170,110,0}

\usepackage{geometry}
\usepackage{hyperref}
\hypersetup{%
  colorlinks=false,
  pdfborder={0 0 1},
  linkbordercolor=red,
  citebordercolor=red,
  urlbordercolor=red
}
\usepackage{cleveref}

\definecolor{darkgreen}{RGB}{0,100,0}

\allowdisplaybreaks
\newcommand{\dd}{\mathrm{d}}

\numberwithin{equation}{section}
\newtheorem{theorem}{Theorem}[section]

\newtheorem{lemma}[theorem]{Lemma}

\newtheorem{hypothesis}[theorem]{Hypothesis}
\newtheorem{example}[theorem]{Example}
\newtheorem{Remark}[theorem]{Remark}

\begin{document}
\title{Pointwise Uniform Error Bounds for Self-Adjoint Reformulations of a 2D Interior Turning Point Problem with Discontinuous Convection}
\author{
{Shallu\thanks{Centre for Mathematical and Financial Computing, The LNM Institute of Information Technology, Jaipur-302031, Rajasthan, India (\texttt{22pmt001@lnmiit.ac.in})} \, Sudipto Chowdhury\thanks{Centre for Mathematical and Financial Computing, The LNM Institute of Information Technology, Jaipur-302031, Rajasthan, India (\texttt{sudipto.choudhary@lnmiit.ac.in})} \, Vikas Gupta\thanks{Centre for Mathematical and Financial Computing, The LNM Institute of Information Technology, Jaipur-302031, Rajasthan, India (\texttt{vikasg@lnmiit.ac.in})}} 
}
\maketitle
\begin{abstract}
    \noindent
We present a pointwise (maximum-norm) error analysis for a two-dimensional singularly perturbed convection-diffusion problem on $\Omega=(-1,1)^2$ in which the convection coefficient is discontinuous at the internal interface $x=0$ and changes sign across it (a turning-point configuration). We use an integrating-factor transformation to rewrite the model equation in an equivalent weighted, self-adjoint divergence form, removing the explicit convection term from the variational formulation and enabling a Green's-function stability theory for the transformed operator. We analyze the standard bilinear Galerkin finite element method on a tensor-product Shishkin mesh with transition parameters in the coordinate directions, separating coarse and layer subregions. Combining discrete Green's function techniques with layer-adapted estimates and anisotropic interpolation, we obtain parameter-uniform pointwise stability and error bounds at mesh points in coarse region $\Omega_{00}$ and the interior-layer region $\Omega_{10}$                                of order $N^{-1}$ up to logarithmic factors.
\end{abstract}
\par
\section{Introduction}\label{section1}
We investigate a class of convection-diffusion boundary value problems posed with homogeneous Dirichlet boundary conditions.
The model problem is written in the form
\begin{subequations}\label{problem}
    \begin{align}
    -\varepsilon \Delta u + \mathbf{b}(x)\cdot\nabla u + c(x,y) u & = g(x,y), \quad \text{in}\quad \Omega = (-1,1) \times (-1,1), \\
    u & = 0\quad \text{on}\quad \Gamma := \partial \Omega.
\end{align} 
\end{subequations}
Here $\varepsilon$ denotes a small perturbation parameter, with $0<\varepsilon\ll 1$. A particular case of \eqref{problem} is of special interest and constitutes the focus of the present study. We take transport to be purely in the $x$-direction and to reverse across the internal interface $x=0$ by setting
\begin{equation}\label{eq:b-turning}
 \mathbf{b}(x)=(b_1(x),b_2(x)),\qquad b_1(x)=\operatorname{sgn}(x)\,a(x),\qquad b_2(x)=0,\qquad x\in(-1,1),
\end{equation}
Let
\[
\Omega_+ := \{(x,y)\in\Omega: x>0\},\qquad \Omega_- := \{(x,y)\in\Omega: x<0\}.
\]
With this choice, \eqref{problem} reduces to
\begin{subequations}\label{eq:simplified-problem}
\begin{align}
 -\varepsilon\Delta u + \operatorname{sgn}(x)\,a(x)\,u_x + c(x,y)\,u &= g(x,y), \quad &&(x,y)\in\Omega,\label{eq:simplified-problem-a}\\
 u &= 0, \quad &&(x,y)\in\Gamma:=\partial\Omega.\label{eq:simplified-problem-b}
\end{align}
\end{subequations}
We assume that $a$, $c$ and $g$ are sufficiently smooth on $\overline\Omega$ and that the coefficients satisfy
\begin{equation}\label{eq:coeff-conditions}
 a(x)\le -\kappa_1<0,\quad c(x,y)\ge \kappa_0>0,\quad c(x,y)-\tfrac12\,\operatorname{sgn}(x)\,a'(x)\ge \kappa>0,\quad\forall\ (x,y)\in\Omega_+\cup\Omega_-.
\end{equation}
For later use, we introduce the differential operator
\begin{equation}\label{eq:operator-L}
Lu(x,y):= -\varepsilon\Delta u + \operatorname{sgn}(x)\,a(x)\,u_x + c(x,y)\,u.
\end{equation}
The constants $\kappa_1>0$ and $\kappa_0>0$ in \eqref{eq:coeff-conditions} are fixed bounds on the variable coefficients: the assumption $a(x)\le -\kappa_1<0$ enforces a sink-type turning line at $x=0$ and a uniformly negative convection strength (in each subdomain $\Omega_{\pm}$), while $c(x,y)\ge \kappa_0>0$ guarantees a uniformly positive reaction. Together with the coercivity condition $c-\tfrac12\,\operatorname{sgn}(x)\,a'(x)\ge \kappa>0$ on $\Omega_{+}\cup\Omega_{-}$, these hypotheses yield $\varepsilon$-robust stability for the weak formulation.

\paragraph{Boundary type and expected layer structure.}
Let $b=(b_1,0)$ with $b_1(x)=\operatorname{sgn}(x)\,a(x)$ and  $a(x)<0$ for all $x\in[-1,1]$. With outward unit normals $n=(-1,0)$ on $x=-1$, $n=(1,0)$ on $x=1$, and $n=(0,\pm1)$ on $y=\pm1$, we obtain the boundary decomposition via the sign of $b\cdot n$:
\begin{itemize}
\item On $x=-1$ one has $b_1(-1)=\operatorname{sgn}(-1)a(-1)=-a(-1)>0$ and hence $b\cdot n=-b_1(-1)=a(-1)<0$, so $x=-1\subset\Gamma^-$ (inflow).
\item On $x=1$ one has $b_1(1)=\operatorname{sgn}(1)a(1)=a(1)<0$ and hence $b\cdot n=b_1(1)=a(1)<0$, so $x=1\subset\Gamma^-$ (inflow).
\item On $y=\pm1$ one has $b\cdot n=0$, so $y=\pm1\subset\Gamma^0$ (characteristic).
\end{itemize}
Consequently, there is no outflow part ($\Gamma^+=\emptyset$), and thus no classical outflow boundary layers. Along the characteristic sides $y=\pm1$ one expects parabolic (characteristic) layers of thickness $\mathcal{O}(\sqrt{\varepsilon})$ generated by crosswind diffusion. Finally, because the horizontal transport points toward the interface from both sides (to the right for $x<0$ and to the left for $x>0$), information accumulates at $x=0$, producing an exponential interior layer of thickness $\mathcal{O}(\varepsilon)$.

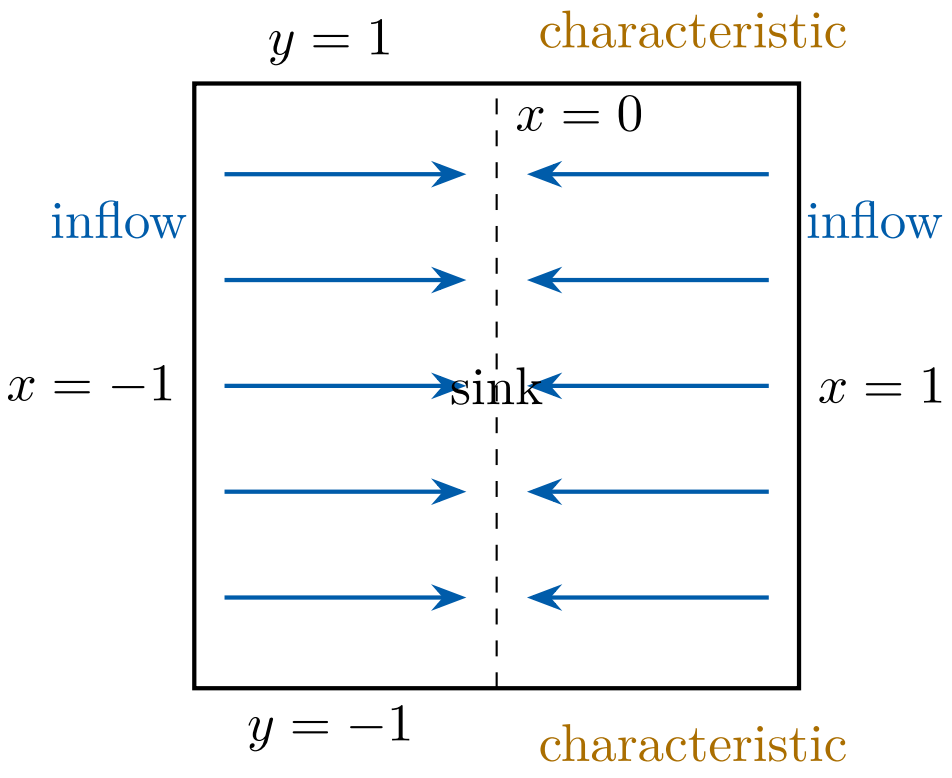
\begin{figure}[h!]
\centering
\begin{tikzpicture}[scale=2.0,>=Stealth]
  \draw[thick] (-1,-1) rectangle (1,1);
  \draw[dashed] (0,-1) -- (0,1) node[pos=0.95,right] {$x=0$};

  \node[below] at (-0.55,-1) {$y=-1$};
  \node[above] at (-0.55,1) {$y=1$};
  \node[left]  at (-1,0) {$x=-1$};
  \node[right] at (1,0) {$x=1$};

  \foreach \yy in {-0.7,-0.35,0,0.35,0.7} {
    \draw[->,myNewColorA,thick] (-0.9,\yy) -- (-0.1,\yy); 
    \draw[->,myNewColorA,thick] (0.9,\yy) -- (0.1,\yy);   
  }

  \node[myNewColorA] at (-1.25,0.55) {inflow};
  \node[myNewColorA] at (1.25,0.55) {inflow};
  \node[myNewColorB] at (0.65,1.18) {characteristic};
  \node[myNewColorB] at (0.65,-1.18) {characteristic};

  \node[black] at (0,0) {sink};
\end{tikzpicture}
\caption{Inflow boundaries at $x=\pm1$ and characteristic boundaries at $y=\pm1$ for $b=(b_1(x),0)$ with a sign change across $x=0$. The opposing transport directions produce a sink-type interior layer at $x=0$.}
\end{figure}

\subsection*{Related work}
Robust numerical analysis for singularly perturbed convection--diffusion problems on layer-adapted meshes is well developed \cite{lins}. A comprehensive account of robust schemes and maximum-norm techniques is given in \cite{Tobiska_book}. A classical Shishkin-mesh Galerkin result for convection--diffusion is provided in \cite{Stynes}. Early a priori analysis of turning-point problems appears in \cite{Berger_84}. Parameter-uniform convergence conditions for difference schemes in turning-point settings are studied in \cite{Farrell_88}. Streamline-diffusion stabilization for turning-point problems is analyzed in \cite{Chen08}. Upwind-type finite element discretizations for convection-dominated problems are discussed in \cite{Hahn_87}. Parameter-uniform collocation for turning-point problems with twin layers is developed in \cite{Kadalbajoo_10}. A parameter-uniform approach covering interior/twin layers is presented in \cite{Kumar_19}. Robust higher-order finite difference schemes for turning-point problems are proposed in \cite{Gupta_21}. A reproducing-kernel method for turning-point models is studied in \cite{Geng_13}. A fitted method for turning-point problems with twin boundary layers is given in \cite{Natesan_98}. FEM analysis on graded meshes for turning-point interior layers is developed in \cite{Becher_16}. Pointwise FEM analysis on piecewise equidistant meshes for turning-point interior layers is given in \cite{Becher18}. Richardson extrapolation for a turning-point model is studied in \cite{Becher_25}. A fitted method for interior-layer parabolic convection--diffusion problems is presented in \cite{Mbayi22}. Delay variants are analyzed in \cite{AasnaRai2}.

Despite this broad literature on robust discretizations, comparatively little work is devoted to genuinely pointwise (maximum-norm) error analysis for convection--diffusion problems with an interior interface, especially in two dimensions. The jump discontinuity and sign change of the convective field across $x=0$ obstruct the standard Green's-function machinery and discrete maximum-principle arguments that are commonly used to obtain $L_\infty$-bounds in smooth-coefficient settings; see, for example, related pointwise FEM analyses in \cite{Becher18,shallu}.

\subsection*{Contributions}
In this work, we derive pointwise (maximum-norm) error bounds for the standard bilinear Galerkin finite element method applied to \eqref{eq:simplified-problem} on a layer-adapted, piecewise-uniform (Shishkin) mesh.  The analysis is based on a discrete Green's function representation of the pointwise error. The resulting estimates are carried out in a region-wise manner, distinguishing between the coarse region $\Omega_{00}$ and the interior-layer region $\Omega_{10}$.

A central device enabling the pointwise analysis is a self-adjoint reformulation of \eqref{eq:simplified-problem}. The convection coefficient is discontinuous at $x=0$ and changes sign across this line. As a result, the standard Galerkin scheme is typically non-monotone in convection-dominated regions and does not supply a discrete maximum principle or barrier-function control \cite{CiarletRaviart73}. Working with the non-symmetric convection term forces discrete Green’s function estimates to involve the adjoint operator. Directional derivatives then appear along a convective direction that reverses across $x=0$. This is a well-known source of nonuniform constants and loss of sharpness \cite{shallu}. To bypass this obstruction, we multiply the equation by a positive integrating factor $F$ satisfying \eqref{eq:IF-condition}. In two dimensions, such a globally defined scalar factor exists only for conservative (curl-free) convection. Since $b_2\equiv 0$, this implies $\partial_y b_1\equiv 0$. Hence, the assumption $b_1=b_1(x)$ is intrinsic here. The transformed principal part becomes weighted diffusion in divergence form. The resulting bilinear form $B_F(\cdot,\cdot)$ is symmetric in $(\cdot,\cdot)_F$.

\smallskip
As a result, we obtain pointwise convergence both in the interior-layer region and in the coarse region. For source points in $\Omega_{00}\cup\Omega_{10}$ we prove a linear-uniform maximum-norm bound with rate $O(N^{-1})$, up to logarithmic factors. In the Green's function representation, the self-adjoint reformulation provides the corresponding $N^{-1}$ (log-modified) control of the diffusion term wherever $G^F_{mn}$ is sufficiently localized. This control is essential for the final estimate. Thus, the conservation structure induced by the integrating factor yields sharper, more robust bounds in $\Omega_{00}\cup\Omega_{10}$. It also avoids the coarse-region rate loss that can occur in non-symmetric formulations.

\smallskip
\noindent\textbf{Novelty:} To the best of our knowledge, this paper is among the first to establish a genuinely pointwise ($L_\infty$) finite element analysis for a two-dimensional convection--diffusion problem in which the convective field has a jump discontinuity at $x=0$ and reverses direction across this internal interface. The approach accommodates competing interior and characteristic boundary layers via independently chosen Shishkin transition parameters in the coordinate directions. A further distinctive feature is the integrating-factor/self-adjoint reformulation, which enables a region-wise discrete Green's function argument for the standard (unstabilized) bilinear Galerkin method in a non-monotone, convection-dominated regime.

\medskip
\noindent\textbf{Paper outline:} Section \ref{section1} presents the convection--diffusion model with an internal interface and the coefficient assumptions, and summarizes the layer structure: an interior layer aligned with the $y$-axis near $x=0$ and characteristic layers near $y=\pm1$. It then states the weak formulation and motivates an integrating-factor transform yielding an equivalent self-adjoint divergence-form operator, enabling the pointwise Green's function analysis. Section \ref{section2} describes the numerical method. We define the bilinear finite element space on a tensor-product Shishkin-type mesh and specify the transition parameters in the $x$- and $y$-directions that reflect the competing layer widths of orders $O(\varepsilon\log N)$ and $O(\sqrt\varepsilon\log N)$, respectively. We then decompose the domain into coarse and layer sub-regions and collect the mesh-size relations needed in the estimates. Section \ref{section3} develops stability estimates for the discrete Green's function associated with the Galerkin scheme. Because the convection direction reverses across $x=0$ and the standard Galerkin method is non-monotone, the analysis is carried out region-wise. In particular, we derive $\varepsilon$-independent (or near $\varepsilon$-independent) bounds when the source point lies in $\Omega_{00}\cup\Omega_{10}$. Section \ref{section4} bounds the two terms that appear in the Green's-function error identity, namely the weighted diffusion contribution and the lower-order (reaction) contribution. Section \ref{section6} assembles these ingredients to prove the main pointwise error estimates: a near-uniform convergence rate in the interior $x$-layer and coarse regions, with a discussion of how this avoids the loss of sharpness that can occur when the explicit convection term is retained (cf.~\cite{shallu}). Finally, Section \ref{section-6} reports numerical experiments based on the double-mesh principle that corroborate the theoretical behavior and illustrate the resolution of the interior and characteristic layers.

\subsection{The Continuous Problem and Self-Adjoint Formulation} 
\paragraph{Why turning points are harder:}\textbf{}
In our discontinuous-convection setting, $b_1(x)=\operatorname{sgn}(x)\,a(x)$ changes sign with a jump across $x=0$, so no global streamline direction exists. The domain splits into two subregions with opposite transport and $x=0$ becomes an internal interface where the convection field is discontinuous; in the attractive case $a(x)\le -\kappa_1<0$ the flow points toward $x=0$ from both sides.
\begin{itemize}
\item \emph{Interface discontinuity:} The coefficient $b_1(x)=\operatorname{sgn}(x)\,a(x)$ jumps at $x=0$, so the principal part contains a convection term with discontinuous coefficient and a sign reversal across an internal interface.
\item \emph{Adjoint mismatch:} In a non-self-adjoint setting, sign changes in $b_1$ generate integration-by-parts terms involving derivatives of an adjoint Green's function that are difficult to bound uniformly.
\item \emph{Lack of monotonicity:} Standard Galerkin discretizations need not satisfy a discrete maximum principle in convection-dominated regions, so oscillatory discrete Green's functions may occur \cite{CiarletRaviart73,KelloggTsan83}.
\item \emph{Multiple layer scales:} Interior and characteristic layers typically scale like $O(\varepsilon)$ and $O(\sqrt\varepsilon)$, forcing anisotropic meshes and delicate inverse/trace estimates.
\end{itemize}

\paragraph{Adjoint difficulty for convection--diffusion:}\textbf{}
In a non-self-adjoint setting one would need to work with an adjoint discrete Green's function. Here we bypass this difficulty by using the integrating-factor reformulation, so that $B_F(\cdot,\cdot)$ is symmetric and $G^F_{mn}$ corresponds to a symmetric operator.

\paragraph{Integrating-factor (self-adjoint) reformulation:}\textbf{}
We sidestep these issues by rewriting \eqref{eq:simplified-problem} in self-adjoint (divergence) form using an integrating factor: convection is absorbed into a positive weight, making the principal part symmetric in a weighted inner product. This yields:
\begin{itemize}
\item \emph{No adjoint-direction bookkeeping:} $G^F_{mn}$ corresponds to a symmetric operator.
\item \emph{No sign-changing convection in the error identity:} Derivative terms such as $(G^F_{mn})_x$ do not arise from the convection part.
\item \emph{Weighted elliptic machinery:} Standard localization tools (Caccioppoli, inverse, and related estimates) apply in a coercive symmetric setting.
\end{itemize}
As a result, keeping convection explicit often leads to region-wise maximum-norm arguments and suboptimal bounds in parts of the coarse region.

\paragraph{Construction of the integrating factor:}\textbf{}
We seek an integrating factor $F(x)>0$ satisfying
\begin{equation}\label{eq:IF-condition}
\varepsilon\,\nabla F(x) + \mathbf b(x)\,F(x)=0.
\end{equation}
Since $F$ depends on $x$ only, this condition reduces to the scalar ODE
\begin{equation}\label{eq:F-ode}
\varepsilon F'(x)+b_1(x)F(x)=0,\qquad x\in(-1,1),
\end{equation}
with the explicit positive solution
\begin{equation}\label{eq:F-explicit}
F(x)=\exp\!\left(-\frac{1}{\varepsilon}\int_{x_0}^{x} b_1(s)\,\mathrm ds\right)>0,
\end{equation}
where $x_0\in[-1,1]$ is arbitrary (different choices scale $F$ by a positive constant only).
\\
If $F$ satisfies \eqref{eq:IF-condition}, a product-rule calculation gives the key identity
\begin{equation}\label{eq:SA-identity}
F\,\big(-\varepsilon\Delta u + \mathbf b\cdot\nabla u\big)
= -\nabla\cdot\big(\varepsilon F\nabla u\big)
+ \big(\varepsilon\nabla F + \mathbf b F\big)\cdot\nabla u
= -\nabla\cdot\big(\varepsilon F\nabla u\big),
\end{equation}
so the convection term is absorbed into the diffusion operator.
Multiplying \eqref{eq:simplified-problem} by $F$ and using \eqref{eq:SA-identity} yields
\begin{equation}\label{eq:weighted-div-form}
-\nabla\cdot\big(\varepsilon F\nabla u\big) + F c\,u = F g\qquad\text{in }\Omega.
\end{equation}
The associated weak formulation is symmetric in $(v,w)_F:=\int_{\Omega}Fvw$, with homogeneous Dirichlet boundary conditions.

\paragraph{Model problem and layer structure:}\textbf{}
If the convection field depends on $(x,y)$ in a nonconservative way, then no globally defined scalar integrating factor can eliminate $\mathbf {b} \cdot\nabla u$ on a simply connected domain and the operator remains genuinely non-self-adjoint \cite{Evans10}. In the present paper we avoid this obstruction by assuming $\mathbf b=\mathbf b(x)$ from the outset. Under this assumption, \eqref{eq:simplified-problem} is our model problem and we record it again for convenience:
\begin{subequations}\label{current problem1}
\begin{align}
-\varepsilon \Delta u + b_1(x)\,u_x + c(x,y)u &= g(x,y), \quad &&(x,y)\in\Omega=(-1,1)\times(-1,1),\\
 u &= 0,\quad &&(x,y)\in\partial\Omega,
\end{align}
\end{subequations}
with $b_1(x)=\operatorname{sgn}(x)a(x)$ and coefficient conditions \eqref{eq:coeff-conditions}. The sign change and jump at $x=0$ create a sink-type interior layer of width $O(\varepsilon)$, while the absence of convection in the $y$-direction together with homogeneous Dirichlet data produces characteristic (parabolic) boundary layers of width $O(\sqrt\varepsilon)$ near $y=\pm1$ (cf.~\cite{shallu}).

\paragraph{Self-adjoint weak formulation:}\textbf{}
The self-adjoint form of \eqref{current problem1} is
\begin{subequations}\label{self-adjoint-form}
\begin{align}
-\nabla\cdot(\varepsilon F(x) \nabla u) + F(x)c(x,y) u &= F(x)g(x,y), \quad \text{in }\Omega = (-1,1) \times (-1,1),\\
 u &= 0,\quad \text{on }\Gamma = \partial \Omega.
\end{align}
\end{subequations}
Here $F(x)$ is the integrating factor, e.g.,
\begin{equation*}
    F(x) = e^{-\frac{1}{\varepsilon}\int_{-1}^x b_1(s)\,\dd s}.
\end{equation*}

The weak formulation is: find $u\in H_0^1(\Omega)$ such that
\begin{equation*}
\varepsilon \int_\Omega F(x)\nabla u\cdot \nabla v\, \dd x\dd y + \int_\Omega F(x)c(x,y)uv\, \dd x\dd y
= \int_\Omega F(x)g(x,y)v\, \dd x\dd y \quad \forall\, v\in H_0^1(\Omega),
\end{equation*}
that is,
\begin{equation}\label{weak-formulation}
B_F(u,v) = (Fg,v)\quad \forall\, v,u \in H^1_0(\Omega),
\end{equation}
where
\begin{equation}\label{weak}
B_F(u,v) = (\varepsilon F(x)\nabla u, \nabla v)  +(cF(x)u,v) \quad \forall\,u,v \in H^1_0(\Omega).
\end{equation}
The following theorem states the well-posedness of \eqref{weak-formulation}.
\begin{lemma}[Equivalence of \eqref{current problem1} and \eqref{self-adjoint-form}]
Assume $F\in C^1([-1,1])$ satisfies
\begin{equation*}
\varepsilon F'(x)+b_1(x)F(x)=0\qquad\text{for }x\in(-1,1),
\end{equation*}
and $F(x)>0$ on $[-1,1]$. Then a function $u$ satisfies \eqref{current problem1} if and only if it satisfies \eqref{self-adjoint-form} (with the same Dirichlet boundary condition $u|_{\Gamma}=0$).
\end{lemma}
\begin{proof}
\emph{(\eqref{current problem1}$\Rightarrow$\eqref{self-adjoint-form})} Multiply the PDE in \eqref{current problem1} by $F(x)$. Using the product rule,
\[
-\nabla\cdot(\varepsilon F\nabla u)= -\varepsilon F\Delta u-\varepsilon\nabla F\cdot\nabla u.
\]
Since $F$ satisfies $\varepsilon\nabla F+\mathbf bF=0$ (here $\mathbf b=(b_1,0)$), we have $-\varepsilon\nabla F\cdot\nabla u=\mathbf b\cdot\nabla u\,F$. Hence
\[
F\,(-\varepsilon\Delta u+\mathbf b\cdot\nabla u)= -\nabla\cdot(\varepsilon F\nabla u),
\]
which converts the convection--diffusion operator to divergence form. Adding the reaction and right-hand side terms yields \eqref{self-adjoint-form}. The boundary condition is unchanged because the unknown remains $u$.

\emph{(\eqref{self-adjoint-form}$\Rightarrow$\eqref{current problem1})} Starting from \eqref{self-adjoint-form} and expanding $-\nabla\cdot(\varepsilon F\nabla u)$ gives
\[
-\varepsilon F\Delta u-\varepsilon\nabla F\cdot\nabla u+Fc\,u=Fg.
\]
Using again $\varepsilon\nabla F+\mathbf bF=0$ and dividing by $F>0$ yields \eqref{current problem1}.
\end{proof}

We discretize the weak problem \eqref{weak-formulation} by conforming bilinear finite elements on a layer-adapted rectangular mesh.

\paragraph{Finite element space.}
Let $\mathcal{T}_h$ be an edge-to-edge partition of $\overline\Omega$ into axis-parallel rectangles. The conforming bilinear space with homogeneous Dirichlet boundary conditions is
\begin{equation}\label{sh}
S_h := \Big\{ v\in \mathcal{C}^0(\overline\Omega):\ v=0\ \text{on }\partial\Omega,\ \ v|_{\tau}\ \text{is bilinear in $(x,y)$ for all }\tau\in\mathcal{T}_h\Big\}.
\end{equation}

\paragraph{Discrete Green's function framework:}\textbf{}
A key difficulty in deriving maximum-norm (pointwise) bounds for internal-interface convection--diffusion problems is the convection term in a discrete Green's function argument. For the standard Galerkin method one works with the non-symmetric bilinear form \cite{shallu}
\[
B(u,v)=(\varepsilon\nabla u,\nabla v) + (\mathbf b\cdot\nabla u,v) + (cu,v),
\]
which enters the nodal error representation. Using the integrating-factor/self-adjoint reformulation, we instead work with the symmetric bilinear form $B_F(\cdot,\cdot)$ and its associated \emph{weighted} discrete Green's function.

Fix a mesh node $(x_m,y_n)\in\Omega^N$. The weighted discrete Green's function $G^F_{mn} \in S_h$ (associated with $B_F(\cdot,\cdot)$) is defined by
\begin{equation}\label{eq:green_def}
\begin{aligned}
B_F(v_h,G^F_{mn}) &= \delta^{F}_{mn}(v_h) \qquad &&\forall\,v_h\in S_h,\\
G^F_{mn} &= 0 \qquad &&\text{on }\partial\Omega,
\end{aligned}
\end{equation}
where $\delta^{F}_{mn}$ is the \emph{weighted nodal delta functional} at $(x_m,y_n)$, defined by
\[
\delta^{F}_{mn}(v_h):=F(x_m)\,v_h(x_m,y_n)\qquad\forall\,v_h\in S_h.
\]
\noindent The existence and uniqueness of $G^F_{mn}\in S_h$ follow from the coercivity of $B_F(\cdot,\cdot)$ and the finite dimensionality of $S_h$. Here $F(x) = \exp\!\bigl(-\frac{1}{\varepsilon} \int_{-1}^x \operatorname{sgn}(s)\,a(s)\,ds\bigr)>0$. With this choice, nodal errors admit a representation in terms of $G^F_{mn}$, so sharp maximum-norm bounds require stability estimates for $G^F_{mn}$.

\noindent\textbf{Assumptions on $F$ and weighted norms.} Throughout, we assume that $F$ is uniformly bounded on $[-1,1]$, i.e., $0<F_{\min}\le F(x)\le F_{\max},$ and we measure functions in the associated weighted energy norm
\begin{equation} \label{weighted-energy-norm}
\|v\|_{1,\varepsilon,F}^2 := \varepsilon\,\|\sqrt{F}\,\nabla v\|_{L^2(\Omega)}^2 + \|\sqrt{F}\,v\|_{L^2(\Omega)}^2.
\end{equation}
For the symmetric bilinear form $B_F(\cdot,\cdot)$, coercivity in this norm is discussed later (cf.~\cite{Tobiska_book}). For the Galerkin error $e_h:=u-u_h$ (\eqref{weak-formulation}), insert an interpolant $Iu$ and use Galerkin orthogonality to obtain
\[
(u_h-Iu)(x_m,y_n)=\frac{1}{F(x_m)}\,B_F(Iu-u,G^F_{mn}).
\]
Since $B_F(\cdot,\cdot)$ is symmetric, the right-hand side can be estimated by combining interpolation bounds for $Iu-u$ with energy-type stability estimates for $G^F_{mn}$.
\begin{theorem}[Coercivity and well-posedness]\label{thm:coercivity}
Assume the coefficient conditions \eqref{eq:coeff-conditions}, and let $F$ satisfy \eqref{eq:F-explicit} with $0<F_{\min}\le F(x)\le F_{\max}$ on $[-1,1]$.
\begin{enumerate}
\item[(i)] \emph{Coercivity of the weighted symmetric form.} For $B_F(\cdot,\cdot)$ defined in \eqref{weak-formulation} and the weighted energy norm \eqref{weighted-energy-norm},
\begin{equation}\label{eq:BF-coercive}
B_F(v,v)\ge \min\{1,\kappa_0\}\,\|v\|_{1,\varepsilon,F}^2\qquad\forall v\in H_0^1(\Omega).
\end{equation}
\item[(ii)] \emph{Local derivative control.} For any measurable subset $K\subset\Omega$ and any $v\in H_0^1(\Omega)$,
\begin{equation}\label{eq:F-derivative-from-energy}
\|\sqrt{F}\,v_x\|_{L^2(K)}\le \varepsilon^{-1/2}\,\|v\|_{1,\varepsilon,F},
\qquad
\|\sqrt{F}\,v_y\|_{L^2(K)}\le \varepsilon^{-1/2}\,\|v\|_{1,\varepsilon,F}.
\end{equation}
\end{enumerate}
In particular, the weak problem associated with $B_F$ is well posed.
\end{theorem}
\begin{proof}
(i) Let $v\in H_0^1(\Omega)$. By the definition of $B_F(\cdot,\cdot)$ in \eqref{weak-formulation},
\[
B_F(v,v)=\varepsilon\,\|\sqrt{F}\,\nabla v\|_{L^2(\Omega)}^2+\bigl(c\sqrt{F}\,v,\sqrt{F}\,v\bigr)_{\Omega}.
\]
As in the paper's coercivity argument, we now estimate the reaction term from below using the uniform positivity $c(x,y)\ge\kappa_0>0$:
\[
\bigl(c\sqrt{F}\,v,\sqrt{F}\,v\bigr)_{\Omega}=\int_{\Omega} c\,F\,v^2\,\mathrm{d}x\mathrm{d}y\ge \kappa_0\int_{\Omega}F\,v^2\,\mathrm{d}x\mathrm{d}y=\kappa_0\,\|\sqrt{F}\,v\|_{L^2(\Omega)}^2.
\]
Hence
\[
B_F(v,v)\ge \varepsilon\,\|\sqrt{F}\,\nabla v\|_{L^2(\Omega)}^2+\kappa_0\,\|\sqrt{F}\,v\|_{L^2(\Omega)}^2.
\]
Using \eqref{weighted-energy-norm} and the elementary inequality $\varepsilon A+\kappa_0 B\ge \min\{1,\kappa_0\}\,(\varepsilon A+B)$ for $A,B\ge0$, we obtain
\[
B_F(v,v)\ge \min\{1,\kappa_0\}\,\|v\|_{1,\varepsilon,F}^2,
\]
which proves \eqref{eq:BF-coercive}.

(ii) Let $K\subset\Omega$ be measurable and $v\in H_0^1(\Omega)$. Since $K\subset\Omega$,
\[
\|\sqrt{F}\,v_x\|_{L^2(K)}\le \|\sqrt{F}\,v_x\|_{L^2(\Omega)},
\qquad
\|\sqrt{F}\,v_y\|_{L^2(K)}\le \|\sqrt{F}\,v_y\|_{L^2(\Omega)}.
\]
Moreover, by \eqref{weighted-energy-norm},
\[
\varepsilon\,\|\sqrt{F}\,\nabla v\|_{L^2(\Omega)}^2\le \|v\|_{1,\varepsilon,F}^2.
\]
Combining these bounds and taking square roots yields \eqref{eq:F-derivative-from-energy}.
\end{proof}

In the sequel, we apply \eqref{eq:F-derivative-from-energy} with $v=G^F_{mn}$. Henceforth, we denote $c-\tfrac12\,\tfrac{\partial b_1}{\partial x}=c_0^2$.
\\
To proceed with our analysis, precise bounds on specific derivatives of the solution $u(x,y)$ to the problem \eqref{current problem1} are indispensable. In particular, because $\varepsilon\ll1$ multiplies the diffusion, the solution typically consists of a smooth ``outer'' part together with thin layer contributions whose thickness is determined by dominant balances of the differential operator. We briefly recall the layer mechanisms and how they motivate the decomposition used below.

\paragraph{Interior layer across the turning line $x=0$.}
Because the convective field contains the discontinuous factor $\operatorname{sgn}(x)$, the direction of transport in the $x$--direction reverses when $x$ changes sign. Consequently the line $x=0$ is a \emph{turning line}: characteristics from $x>0$ and $x<0$ point in opposite directions, and one expects a thin region around $x=0$ in which the solution adjusts rapidly so that a single global approximation can match both sides.

\smallskip
\noindent\textbf{(i) Local dominant balance near $x=0$.}
In a small neighbourhood of $x=0$, the sharp variation is mainly \emph{normal} to the line, i.e. in the $x$--direction. To determine the thickness of the corresponding interior layer, we retain only the terms involving $x$--diffusion and $x$--convection at leading order and treat all other contributions (e.g. tangential derivatives and lower-order terms) as higher order in the inner scaling. This gives the reduced one-dimensional balance
\begin{equation}\label{eq:balance-turning}
-\varepsilon\,u_{xx}+\operatorname{sgn}(x)\,a(x)\,u_x\approx0.
\end{equation}
Here $a(x)$ denotes the $x$--convection strength (or its leading approximation near $x=0$), and the symbol $\approx$ indicates that we are extracting the dominant terms for a scaling argument.

\smallskip
\noindent\textbf{(ii) Stretched variable and layer thickness.}
Introduce an inner (stretched) coordinate $X$ via
\[
x=\delta X,\qquad |X|=O(1),
\]
where $\delta>0$ is the (as yet unknown) layer thickness. Writing $u(x,\cdot)=U(X,\cdot)$, the chain rule gives
\[
 u_x=\frac{\partial U}{\partial X}\frac{\partial X}{\partial x}=\delta^{-1}U_X,\qquad
 u_{xx}=\frac{\partial}{\partial x}(\delta^{-1}U_X)=\delta^{-2}U_{XX}.
\]
Substituting these scalings into \eqref{eq:balance-turning} yields
\[
-\varepsilon\,\delta^{-2}U_{XX}+\operatorname{sgn}(\delta X)\,a(\delta X)\,\delta^{-1}U_X\approx0.
\]
Since $\delta>0$, $\operatorname{sgn}(\delta X)=\operatorname{sgn}(X)$. For a nontrivial inner profile, diffusion and convection must balance at leading order, so the magnitudes of the two terms must be comparable:
\[
\varepsilon\,\delta^{-2}\sim\delta^{-1}.
\]
Equivalently, multiplying through by $\delta^{2}$ gives $\varepsilon\sim\delta$, hence
\[
\delta = O(\varepsilon),
\]
so the interior layer across $x=0$ has thickness proportional to $\varepsilon$.

\smallskip
\noindent\textbf{(iii) Exponential structure of the inner correction.}
To see the functional form, differentiate \eqref{eq:balance-turning} once with respect to $x$ and set
\[
v:=u_x.
\]
Then (away from $x=0$, where $\operatorname{sgn}(x)$ is constant) we obtain the first-order equation
\[
-\varepsilon v_x+\operatorname{sgn}(x)a(x)v\approx0.
\]
Rearranging gives
\[
\frac{v_x}{v}\approx\frac{\operatorname{sgn}(x)a(x)}{\varepsilon},
\]
and integrating from a reference point to $x$ implies
\[
v(x)\approx v(0^\pm)\exp\!\left(\frac{1}{\varepsilon}\int_{0}^{x}\operatorname{sgn}(s)a(s)\,\dd s\right).
\]
In the simplest constant-coefficient picture (taking $a$ approximately constant near $x=0$), this reduces to
\[
v(x)\approx C_\pm\exp\!\left(\frac{\operatorname{sgn}(x)a}{\varepsilon}x\right)
= C_\pm\exp\!\left(\frac{a}{\varepsilon}|x|\right),
\]
which is exponential in $|x|$.

\smallskip
\noindent\textbf{(iv) Decay ensured by a uniform sign condition on $a$.}
Assume the uniform negativity condition $a(x)\le -\kappa_1<0$. Then, for $x>0$, $\operatorname{sgn}(x)a(x)=a(x)\le-\kappa_1$, while for $x<0$, $\operatorname{sgn}(x)a(x)=-a(x)\ge \kappa_1$. In either case, the exponent in the preceding representation has sign such that $v$ decays as one moves away from the turning line $x=0$. More precisely,
\[
|v(x)|\lesssim \exp\!\left(-\frac{\kappa_1}{\varepsilon}|x|\right).
\]

and hence derivative estimates inherit the characteristic interior-layer factor
\[
\exp\!\left(-\kappa_1|x|/\varepsilon\right).
\]

\smallskip
\noindent\textbf{(v) Notation for the layer component.}
The preceding analysis indicates that the solution develops an \emph{interior} transition region of thickness $\delta=O(\varepsilon)$ centred on the turning line $x=0$, in which $x$--derivatives are amplified by factors of $\varepsilon^{-1}$ and in which $u_x$ (and higher $x$--derivatives) decay exponentially away from $x=0$.
We represent \emph{all} contributions associated with this $O(\varepsilon)$ interior layer by a separate function, denoted by $L_1$. Concretely, $L_1$ is the component of $u$ designed to carry the rapid $x$--variation and the factor $\exp(-\kappa_1|x|/\varepsilon)$ appearing in the derivative bounds.

\paragraph{Characteristic boundary layers along $y=\pm1$.}
We next consider the horizontal sides of the domain, $y=1$ (top) and $y=-1$ (bottom).
Along these boundaries, the convection field is \emph{tangential} (parallel) to the boundary: the outward unit normal is $n=(0,\pm1)$, and tangentiality means that the normal convective flux vanishes,
\[
b\cdot n=0\quad\text{on }y=\pm1
\]
(equivalently, the $y$--component of convection is zero there), so convection transports information essentially only in the $x$--direction.
This is precisely the \emph{characteristic} situation: since the convective field has no inward-pointing normal component on $y=\pm1$, convection alone cannot, in general, enforce the prescribed boundary values there.
Instead, the boundary condition is satisfied through a thin strip in which diffusion in the normal direction becomes comparable to tangential transport.

\smallskip
\noindent\textbf{(i) Reduced balance near $y=\pm1$.}
In a narrow neighbourhood of $y=\pm1$, the rapid variation is predominantly in the $y$--direction, while $x$--variation remains on an $O(1)$ scale.
Accordingly, to capture the leading-order layer mechanism we retain (a) diffusion in the normal direction and (b) tangential convective transport, arriving at
\begin{equation}\label{eq:balance-characteristic}
-\varepsilon\,u_{yy}+a\,u_x\approx0.
\end{equation}
Here $a$ denotes the (local) $x$-convection strength (evaluated/approximated near $y=\pm1$), and $\approx$ indicates that we have dropped terms that are of higher order under the boundary-layer scaling.

\smallskip
\noindent\textbf{(ii) Why this is a ``parabolic/characteristic'' layer.}
The operator in \eqref{eq:balance-characteristic} has the form ``transport in $x$'' plus ``diffusion in $y$''.
After dividing by $a$ (formally, for $a\neq0$), the balance resembles a heat equation with $x$ playing the role of a time-like variable and $y$ the role of a spatial variable.
This anisotropy is the reason the layer thickness is $O(\sqrt\varepsilon)$ (as in classical parabolic scaling) rather than $O(\varepsilon)$.

\smallskip
\noindent\textbf{(iii) Stretched normal coordinate and thickness.}
To resolve the boundary layer, introduce an inner variable $Y$ measured in the inward normal direction.
Near $y=1$ we set
\[
y = 1-\delta Y,\qquad Y\ge 0,
\]
and near $y=-1$ we set
\[
y = -1+\delta Y,\qquad Y\ge 0.
\]
In both cases, $Y=0$ corresponds to the boundary and $Y=O(1)$ corresponds to distances $|1\mp y|=O(\delta)$ into the domain.
With $u(x,y)=U(x,Y)$, the chain rule gives
\[
 u_y = \pm\delta^{-1}U_Y,\qquad
 u_{yy}=\delta^{-2}U_{YY},
\]
whereas
\[
 u_x = U_x
\]
is not amplified because $x$ is not rescaled.
Substituting into \eqref{eq:balance-characteristic} yields
\[
-\varepsilon\,\delta^{-2}U_{YY}+a\,U_x\approx0.
\]
A nontrivial boundary-layer profile requires the retained terms to be comparable, hence
\[
\varepsilon\,\delta^{-2}\sim 1,
\]
so
\[
\delta^2\sim \varepsilon\quad\Rightarrow\quad \delta=O(\sqrt{\varepsilon}).
\]
Thus crosswind (normal) diffusion produces \emph{characteristic (parabolic-type) boundary layers} of thickness $O(\sqrt\varepsilon)$ adjacent to $y=1$ and $y=-1$.

\smallskip
\noindent\textbf{(iv) Expected decay rate in the $y$--layers.}
While the scaling $\delta=O(\sqrt\varepsilon)$ is determined by balancing $-\varepsilon u_{yy}$ with tangential transport, the \emph{exponential} decay in $y$ that appears in later estimates is tied to the presence of a uniformly positive reaction term.
Indeed, under the standing assumption $c(x,y)\ge \kappa_0>0$ (cf.~\eqref{eq:coeff-conditions}), the normal-layer behaviour includes the stabilizing balance
\[
-\varepsilon\,w_{yy}+c\,w\approx 0,
\]
whose constant-coefficient prototype $-\varepsilon w_{yy}+\kappa_0 w=0$ has solutions decaying like $\exp(-\sqrt{\kappa_0/\varepsilon}\,\mathrm{dist}(y,\{\pm1\}))$.
This explains the appearance of factors of the form $\exp\!\big(-\sqrt{\kappa_0/\varepsilon}\,(1\mp y)\big)$ in the derivative bounds for $L_2$ and $L_{12}$.

\smallskip
\noindent\textbf{(iv) Notation for the characteristic layer component.}
We collect the contributions associated with these boundary layers into a component $L_2$.
In particular, $L_2$ is intended to capture the rapid variation in $y$ near $y=\pm1$; correspondingly, each $y$--derivative typically introduces a factor of order $\delta^{-1}=O(\varepsilon^{-1/2})$, matching the $\varepsilon^{-j/2}$ behaviour that appears in the uniform estimates.

\paragraph{Combined layers near $(0,\pm1)$.}
The interior layer at $x=0$ intersects the characteristic boundaries at the corner points $(0,1)$ and $(0,-1)$.
In neighbourhoods of these points, two distinct fast scalings are simultaneously active:
\begin{itemize}
\item an $x$--scale of thickness $O(\varepsilon)$ generated by the turning-line mechanism (carried by $L_1$), and
\item a $y$--scale of thickness $O(\sqrt\varepsilon)$ generated by the characteristic boundary-layer mechanism (carried by $L_2$).
\end{itemize}
Because both adjustments must occur at once, an additional correction is required which is localized in \emph{both} directions.
This produces a combined (interaction/corner) layer whose size decays away from $(0,\pm1)$ in the two stretched variables.
At the level of pointwise bounds, one expects a product-type behaviour, i.e. decay in $|x|/\varepsilon$ multiplied by decay in $(1\mp y)/\sqrt\varepsilon$.
We collect these interaction terms in $L_{12}$.

\paragraph{Regular remainder.}
After extracting the singularly perturbed features into $L_1$, $L_2$, and $L_{12}$, the remaining part of the solution varies only on $O(1)$ scales.
We therefore define the \emph{regular remainder} $S$ by
\[
S := u-(L_1+L_2+L_{12}).
\]
By construction (and under the stated compatibility assumptions), $S$ is uniformly smooth on $\overline\Omega$: its derivatives up to the required order stay bounded independently of $\varepsilon$.
This yields the decomposition
\[
u=S+L_1+L_2+L_{12}.
\]
The scaling arguments explain the derivative structure recorded later: differentiation in $x$ across the $O(\varepsilon)$ interior layer produces factors $O(\varepsilon^{-1})$, whereas differentiation in $y$ across the $O(\sqrt\varepsilon)$ characteristic layers produces factors $O(\varepsilon^{-1/2})$.
The following hypothesis (cf.~\cite{shallu}) formulates the decomposition used throughout and records the parameter-explicit pointwise bounds on the component functions.

\smallskip

\begin{hypothesis}[Solution decomposition]\label{decompositionu}
Let $g \in C^{3,\xi}(\overline{\Omega})$ with $\xi\in(0,1]$, and assume the corner compatibility conditions $g(-1,-1)=g(-1,1)=g(1,-1)=g(1,1)=0$. Then the solution admits the decomposition
\[
 u = S + L_1 + L_2 + L_{12},
\]
where $S$ is the regular part, $L_1$ contains the interior layer near $x=0$, $L_2$ contains the characteristic boundary layers near $y=\pm1$, and $L_{12}$ contains the combined layers near $(0,\pm1)$. Moreover, for all $(x,y)\in\overline\Omega$ and all integers $i,j\ge0$ with $0\le i+j\le 3$,
\begin{align*}
\left| \partial_x^i\partial_y^j S(x,y) \right| &\le C,\\
\left| \partial_x^i\partial_y^j L_1(x,y) \right| &\le C\,\varepsilon^{-i}\,\exp\!\left(-\tfrac{\kappa_1 |x|}{\varepsilon}\right),\\
\left| \partial_x^i\partial_y^j L_2(x,y) \right| &\le C\,\varepsilon^{-j/2}\,\Bigl( \exp\!\left(-\sqrt{\tfrac{\kappa_0}{\varepsilon}}(1+y)\right)+\exp\!\left(-\sqrt{\tfrac{\kappa_0}{\varepsilon}}(1-y)\right)\Bigr),\\
\left| \partial_x^i\partial_y^j L_{12}(x,y) \right| &\le C\,\varepsilon^{-i-j/2}\,\exp\!\left(-\tfrac{\kappa_1 |x|}{\varepsilon}\right)
\Bigl( \exp\!\left(-\sqrt{\tfrac{\kappa_0}{\varepsilon}}(1+y)\right)+\exp\!\left(-\sqrt{\tfrac{\kappa_0}{\varepsilon}}(1-y)\right)\Bigr).
\end{align*}
\end{hypothesis}

\section{Discretization on Layer-Adapted Mesh}\label{section2}

\paragraph{Tensor-product Shishkin mesh.}
The solution exhibits an interior layer near $x=0$ and characteristic boundary layers near $y=\pm1$. To resolve both scales, we employ a tensor-product Shishkin-type mesh, constructed independently in the $x$- and $y$-directions. Let $N\ge 4$ be an even integer and define the transition parameters (with a fixed mesh parameter $\rho\geq 5/2$):
\[
\lambda_x = \min\left(\frac{\rho\varepsilon}{\kappa_1} \log N, \frac{1}{2}\right) , \quad \lambda_y = \min\left(\rho\sqrt{\frac{\varepsilon}{\kappa_0}} \log N,  \frac{1}{4}\right).
\]

\paragraph{$x$-mesh.}
On $[0,1]$ we set
\begin{equation}\label{eq:x-mesh}
 x_i=
 \begin{cases}
   \dfrac{2\lambda_x}{N}i, & i=0,1,\dots,\dfrac{N}{2},\\[4pt]
   \lambda_x+\dfrac{2}{N}(1-\lambda_x)\left(i-\dfrac{N}{2}\right), & i=\dfrac{N}{2}+1,\dots,N,
 \end{cases}
\end{equation}
so that $[0,\lambda_x]$ and $[\lambda_x,1]$ each contain $N/2$ subintervals. By symmetry, we extend this construction to $[-1,0]$ to obtain a mesh on $[-1,1]$.

\paragraph{$y$-mesh.}
On $[-1,1]$ we set
\begin{equation}\label{eq:y-mesh}
 y_j=
 \begin{cases}
   -1+\dfrac{4j}{N}\lambda_y, & j=0,1,\dots,\dfrac{N}{4},\\[4pt]
   -1+\lambda_y+\dfrac{2}{N}(2-2\lambda_y)\left(j-\dfrac{N}{4}\right), & j=\dfrac{N}{4}+1,\dots,\dfrac{3N}{4},\\[4pt]
   1-4\lambda_y\left(1-\dfrac{j}{N}\right), & j=\dfrac{3N}{4}+1,\dots,N.
 \end{cases}
\end{equation}
This yields a fine mesh in the boundary-layer strips $[-1,-1+\lambda_y]\cup[1-\lambda_y,1]$ and a coarse mesh in the interior $[-1+\lambda_y,1-\lambda_y]$.

\begin{figure}[ht]
\centering
\begin{minipage}{0.44\textwidth}
\centering
\includegraphics[width=\linewidth]{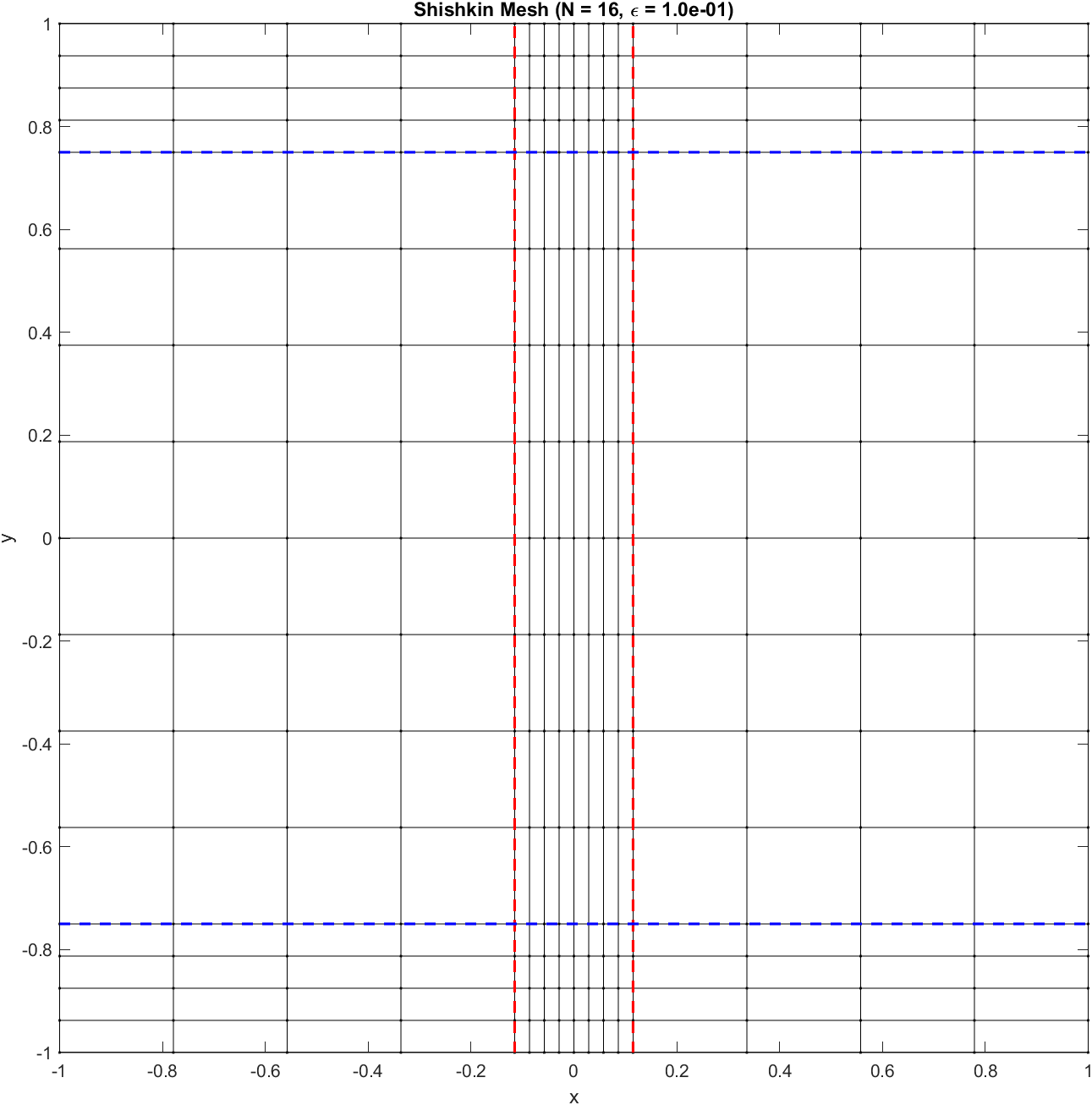}
\caption{Shishkin mesh}
\label{fig:img1}
\end{minipage}
\hfill
\begin{minipage}{0.42\textwidth}
\centering
\includegraphics[width=\linewidth]{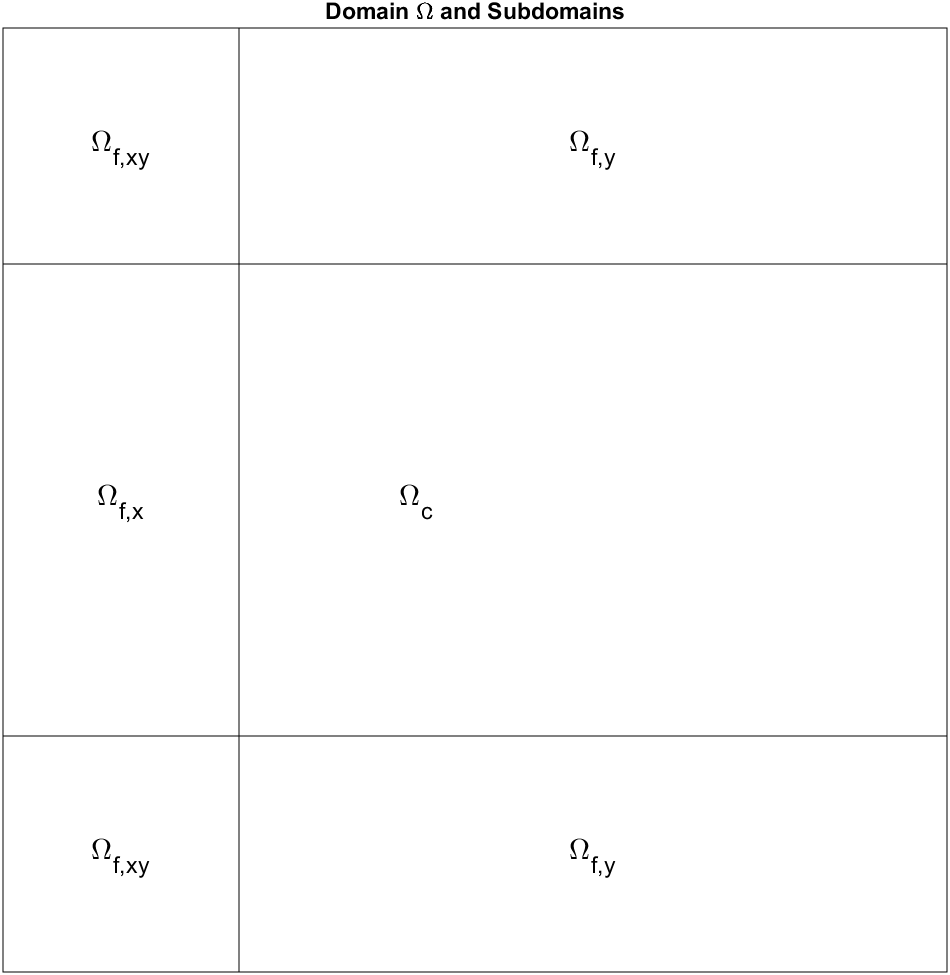}
\caption{Domain $\Omega$ and subdomains}
\label{fig:img2}
\end{minipage}
\end{figure}

\paragraph{Tensor-product grid and element sizes.}
The global set of mesh nodes is the tensor product
\[
\Omega^N:=\{(x_i,y_j)\in\overline\Omega: i=0,1,\dots,N,\ j=0,1,\dots,N\},
\]
and axis-parallel lines through these nodes generate the rectangular partition $\mathcal{T}_h$.
In the fine (layer) subintervals and in the coarse parts, the mesh sizes are
\[
 h_x=\frac{2\lambda_x}{N},\qquad h_y=\frac{4\lambda_y}{N},\qquad H_x=\frac{2(1-\lambda_x)}{N},\qquad H_y=\frac{4(1-\lambda_y)}{N}.
\]

\paragraph{Subdomain decomposition.}
For the Green's-function estimates it is convenient to distinguish the coarse region from the fine layer regions. Exploiting symmetry with respect to the $y$-axis, we work on the reduced half-domain $\Omega_+=[0,1]\times[-1,1]$ and define (cf.~\cite{shallu})
\begin{align*}
\Omega_{00}^+ &:= [\lambda_x,1]\times[-1+\lambda_y,1-\lambda_y], &
\Omega_{10}^+ &:= [0,\lambda_x]\times[-1+\lambda_y,1-\lambda_y],\\
\Omega_{01}^+ &:= [\lambda_x,1]\times\big([-1,-1+\lambda_y]\cup[1-\lambda_y,1]\big),&
\Omega_{11}^+ &:= [0,\lambda_x]\times\big([-1,-1+\lambda_y]\cup[1-\lambda_y,1]\big).
\end{align*}
On the full domain $\Omega=(-1,1)\times(-1,1)$ we set $\Omega_{00}:=\Omega_{00}^+\cup(-\Omega_{00}^+)$ and analogously for the other regions by reflection in $x$.
This decomposition and the subsequent Green's-function bounds follow \cite{shallu}.
\section{Stability of the discrete Green's function}\label{section3}
In this section we collect the stability estimates for the \emph{weighted} discrete Green's function that will be used in the pointwise error representation. A crucial feature of the turning-line geometry is that the quality of the Green's-function bounds depends on the location of the source node $(x_m,y_n)$: if the source lies in $\Omega_{00}\cup\Omega_{10}$, we obtain bounds that are uniform (or nearly uniform up to logarithmic factors) in $\varepsilon$, whereas for source points in $\Omega_{01}\cup\Omega_{11}$ the Green's function typically exhibits $\varepsilon$-dependent growth.

As in \cite{shallu}, we use a tensor-product Shishkin mesh and split $\Omega$ into $\Omega_{00}$, $\Omega_{10}$, $\Omega_{01}$ and $\Omega_{11}$. We also introduce explicit layer weights that quantify the decay of the layer components: an interior-layer weight in $x$ and a characteristic boundary-layer weight in $y$. The interior-layer weight is built from the integrating factor $F(x)$ of the self-adjoint reformulation. Under the monotonicity assumption $a(-s)\le a(s)$ for $s\in[0,1]$, this integrating factor is bounded by one throughout the domain.

\begin{lemma}\cite{shallu}\label{Greens in c}
(Weighted discrete Green's function and auxiliary exponential-weight bounds.)
Let $(x_m,y_n)\in\Omega^N$ be the source point that defines the weighted discrete Green's function $G^F_{mn}$. The following estimates hold.
\begin{enumerate}
    \item[(i)] $\|e^{-\frac{\kappa_1 x}{\varepsilon}}\|_{L^\infty(\Omega_{01})} \leq C N^{-\rho}$ and $\|e^{-\frac{\kappa_1 x}{\varepsilon}}\|_{L^\infty(\Omega_{00})} \leq C N^{-\rho}$.
    \item[(ii)] $\|e^{-\frac{\kappa_1 x}{\varepsilon}}\|_{L^\infty(\Omega_{10})}=1$ and $\|e^{-\frac{\kappa_1 x}{\varepsilon}}\|_{L^\infty(\Omega_{11})}=1$.
    \item[(iii)] $\|e^{-\sqrt{\frac{\kappa_0}{\varepsilon}}(1+y)}+e^{-\sqrt{\frac{\kappa_0}{\varepsilon}}(1-y)}\|_{L^\infty(\Omega_{00})}\leq CN^{-\rho}$ and $\|e^{-\sqrt{\frac{\kappa_0}{\varepsilon}}(1+y)}+e^{-\sqrt{\frac{\kappa_0}{\varepsilon}}(1-y)}\|_{L^\infty(\Omega_{10})}\leq CN^{-\rho}$.
    \item[(iv)] $\|e^{-\sqrt{\frac{\kappa_0}{\varepsilon}}(1+y)}+e^{-\sqrt{\frac{\kappa_0}{\varepsilon}}(1-y)}\|_{L^\infty(\Omega_{01})}=1$ and  $\|e^{-\sqrt{\frac{\kappa_0}{\varepsilon}}(1+y)}+e^{-\sqrt{\frac{\kappa_0}{\varepsilon}}(1-y)}\|_{L^\infty(\Omega_{11})}=1$.
\end{enumerate}
\end{lemma}
\smallskip
\noindent\textbf{Remark.} Items (i)--(iv) simply quantify how the standard layer weights are uniformly small in the coarse region (and in the ``wrong'' fine strip), while they attain their maximum value $1$ inside the corresponding layer regions. In the sequel, these bounds are used to convert pointwise/exponential decay of layer components into $L^\infty$ estimates on $\Omega_{00}$, $\Omega_{10}$, $\Omega_{01}$ and $\Omega_{11}$ when bounding terms involving $G^F_{mn}$.
\smallskip
\begin{lemma}\label{F(x)}
Under the sufficient condition $a(s) \ge a(-s)$ for $s\in[0,1]$, $\|F(x)\|_{L^\infty(\Omega)}\le 1$.
\end{lemma}
\begin{proof}
We use the integrating factor associated with $b_1(x)=\operatorname{sgn}(x)\,a(x)$:
\begin{equation} \label{I(x)}
F(x) = \exp\!\left(-\frac{1}{\varepsilon}\int_{-1}^x \operatorname{sgn}(s)\,a(s)\,\dd s\right)=e^{-\frac{1}{\varepsilon}I(x)},
\end{equation}
where $I(x):=\int_{-1}^x \operatorname{sgn}(s)\,a(s)\,\dd s$. Since $a(s)\le -\kappa_1<0$, we have $-a(s)>0$.

If $x\in[-1,0]$, then $\operatorname{sgn}(s)=-1$ for $s\le x\le 0$, so
\[
I(x)=\int_{-1}^x (-a(s))\,\dd s\ge 0.
\]

If $x\in(0,1]$, then split at $0$ and change variables $s=-u$ on $[-1,0]$:
\[
I(x)=\int_{-1}^{0} (-a(s))\,\dd s+\int_{0}^{x} a(s)\,\dd s
=\int_{0}^{1} (-a(-u))\,\dd u-\int_{0}^{x} (-a(u))\,\dd u.
\]
Using $a(u)\ge a(-u)$ for $u\in[0,1]$ (equivalently $-a(-u)\ge -a(u)$), we obtain
\[
I(x)\ge \int_{0}^{1} (-a(u))\,\dd u-\int_{0}^{x} (-a(u))\,\dd u=\int_{x}^{1} (-a(u))\,\dd u\ge 0.
\]
Hence $I(x)\ge 0$ for all $x\in[-1,1]$, so $F(x)=e^{-I(x)/\varepsilon}\le 1$ and therefore $\|F\|_{L^\infty(\Omega)}\le 1$.
\end{proof}

\begin{lemma}\label{lem:F-bounds}
Under the sufficient condition $a(s)\ge a(-s)$, the integrating factor satisfies
\[
0<F_{\min}:=\min_{x\in[-1,1]}F(x)\le F(x)\le F_{\max}:=1\qquad \forall\,x\in[-1,1].
\]
\end{lemma}
\begin{proof}
The positivity $F(x)>0$ follows from the definition $F(x)=\exp(-I(x)/\varepsilon)$. The upper bound $F(x)\le 1$ is Lemma~\ref{F(x)}.
\end{proof}

\begin{lemma}[Stability in the coarse region]\label{lem:34}
Let $(x_m,y_n)\in\Omega_{00}$ be any mesh node. Then there is a constant $C>0$, independent of $\varepsilon$ and $N$, such that
\begin{itemize}
\item[(i)] $\|G^F_{mn}\|_{1,\varepsilon,F}\le CN$,
\item[(ii)] $\|G^F_{mn}\|\le CN$.
\end{itemize}
\end{lemma}

\begin{proof}
\textbf{(i)} Choose $v_h=G^F_{mn}$ in \eqref{eq:green_def}. With the weighted energy norm
\begin{equation}\label{eq:weighted-energy-norm}
\|v\|_{1,\varepsilon,F}^2 := B_F(v,v),
\end{equation}
we get the identity
\begin{equation}\label{eq:id34}
\|G^F_{mn}\|_{1,\varepsilon,F}^2 = F(x_m)\,G^F_{mn}(x_m,y_n).
\end{equation}
In the coarse region the mesh is quasi-uniform ($h_x\simeq h_y\simeq N^{-1}$). Therefore, for any bilinear $v_h$,
\[
|v_h(x_m,y_n)|\le CN\,\|v_h\|_{L^2(\omega_{mn})},\qquad \omega_{mn}:=\operatorname{supp}\phi_{mn}.
\]
Since $F$ is locally comparable to its value at the node,
\[
\|\sqrt{F}\,v_h\|_{L^2(\omega_{mn})}\ge C\sqrt{F(x_m)}\,\|v_h\|_{L^2(\omega_{mn})}.
\]
Combining these inequalities gives
\begin{equation}\label{eq:inv34}
|G^F_{mn}(x_m,y_n)|
\le \frac{CN}{\sqrt{F(x_m)}}\,\|\sqrt{F}\,G^F_{mn}\|_{L^2(\omega_{mn})}
\le \frac{CN}{\sqrt{F(x_m)}}\,\|G^F_{mn}\|_{1,\varepsilon,F}.
\end{equation}
Substituting \eqref{eq:inv34} into \eqref{eq:id34} and dividing by $\|G^F_{mn}\|_{1,\varepsilon,F}$, then using $\|F\|_{L^{\infty}(\Omega)}\le 1$, we obtain $\|G^F_{mn}\|_{1,\varepsilon,F}\le CN$.\\
\textbf{(ii)} From \eqref{eq:id34},
\begin{equation}\label{eq:peak_derivation}
|G^F_{mn}(x_m,y_n)| = \frac{\|G^F_{mn}\|_{1,\varepsilon,F}^2}{F(x_m)}.
\end{equation}
Using part (i) gives the peak bound
\begin{equation}\label{eq:peak_bound}
|G^F_{mn}(x_m,y_n)|\le C N^2.
\end{equation}
On the quasi-uniform mesh in $\Omega_{00}$ we have $h_xh_y\simeq N^{-2}$, so
\begin{equation}\label{eq:l2_equivalence}
\|G^F_{mn}\|^2
\le C\sum_{i,j} h_xh_y\,|G^F_{mn}(x_i,y_j)|^2
\le C N^{-2}\sum_{i,j}|G^F_{mn}(x_i,y_j)|^2.
\end{equation}
Assume the usual exponential decay away from the source node,
\begin{equation}\label{eq:decay_prop}
|G^F_{mn}(x_i,y_j)|\le |G^F_{mn}(x_m,y_n)|\,\rho^{|i-m|+|j-n|},\qquad \rho\in(0,1),
\end{equation}
with $\rho$ independent of $\varepsilon$ and $N$. Substituting into \eqref{eq:l2_equivalence} and summing the geometric series yields
\begin{equation}\label{eq:global_peak_rel}
\|G^F_{mn}\| \le C N^{-1}\,|G^F_{mn}(x_m,y_n)|.
\end{equation}
Combining \eqref{eq:global_peak_rel} with \eqref{eq:peak_bound} gives $\|G^F_{mn}\|\le CN$.
\end{proof}
\begin{lemma}[Stability in the $x$-layer region]\label{lem:36_detailed}
If the source node $(x_m,y_n)$ lies in the $x$-layer region $\Omega_{10}$, then there exists a constant $C>0$, independent of $\varepsilon$ and $N$, such that
\begin{itemize}
\item[(i)] $\|G^F_{mn}\|_{1,\varepsilon,F} \le C N^{1/2}\log ^{1/2} N$,
\item[(ii)] $\|G^F_{mn}\| \le C N^{1/2}\ln^{1/2} N$.
\end{itemize}
\end{lemma}

\begin{proof}
\textbf{(i)} Take $v_h=G^F_{mn}$ in the Green's-function definition to obtain
\begin{equation}\label{eq:en_id_layer}
\|G^F_{mn}\|_{1,\varepsilon,F}^2 = F(x_m)\,G^F_{mn}(x_m,y_n).
\end{equation}
Because $G^F_{mn}=0$ on $\partial\Omega$, the Fundamental Theorem of Calculus gives the decomposition
\begin{equation}\label{eq:ftc_split}
|G^F_{mn}(x_m,y_n)|
\le \int_{x_m}^{\lambda_x}|(G^F_{mn})_x(t,y_n)|\,dt
+ \int_{\lambda_x}^{1}|(G^F_{mn})_x(t,y_n)|\,dt.
\end{equation}
The second term is a tail integral in the coarse region and satisfies
\[
\int_{\lambda_x}^{1}|(G^F_{mn})_x|\,dt \le C N^{1/2}\,\|G^F_{mn}\|_{1,\varepsilon,F}.
\]
For the first term, set $\omega=[x_m,\lambda_x]\times[y_{n-1},y_n]$. Using bilinearity and Cauchy--Schwarz,
\begin{equation}\label{eq:cs_layer}
\int_{x_m}^{\lambda_x}|(G^F_{mn})_x(t,y_n)|\,dt
\le C N\sqrt{\operatorname{Area}(\omega)}\,\|(G^F_{mn})_x\|_{L^2(\omega)}.
\end{equation}
In $\Omega_{10}$ we have $\operatorname{Area}(\omega)\le C N^{-1}\lambda_x$ with $\lambda_x=\rho\varepsilon\ln N$. Moreover, local comparability of $F$ on $\omega$ implies
\begin{equation}\label{eq:norm_rel_layer}
\|(G^F_{mn})_x\|_{L^2(\omega)}
\le \frac{C\varepsilon^{-1/2}}{\sqrt{F(x_m)}}\,\|G^F_{mn}\|_{1,\varepsilon,F}.
\end{equation}
Combining \eqref{eq:cs_layer} and \eqref{eq:norm_rel_layer} yields
\begin{equation}\label{eq:grad_final}
\int_{x_m}^{\lambda_x}|(G^F_{mn})_x|\,dt
\le \frac{C N^{1/2}\ln^{1/2} N}{\sqrt{F(x_m)}}\,\|G^F_{mn}\|_{1,\varepsilon,F}.
\end{equation}
Insert this bound (together with the tail estimate) into \eqref{eq:ftc_split}, then substitute into \eqref{eq:en_id_layer}. Dividing by $\|G^F_{mn}\|_{1,\varepsilon,F}$ and using $\|F\|_{L^{\infty}(\Omega)}\le 1$ gives
\begin{equation}\label{eq:energy_final_bound}
\|G^F_{mn}\|_{1,\varepsilon,F} \le C N^{1/2}\ln^{1/2} N.
\end{equation}\\
\textbf{(ii)} From \eqref{eq:en_id_layer} and \eqref{eq:energy_final_bound}, the peak value satisfies
\begin{equation}\label{eq:peak_val}
|G^F_{mn}(x_m,y_n)| \le C N\ln N.
\end{equation}
Using the discrete $L^2$-norm equivalence in $\Omega_{10}$ with $\operatorname{Area}(\tau)\le C\varepsilon\ln NN^{-2}$ and the exponential decay
\begin{equation}\label{eq:l2_decay_sum}
\|G^F_{mn}\|^2
\le \frac{C\varepsilon\ln N}{N^2}\,|G^F_{mn}(x_m,y_n)|^2\sum_{i,j}\rho^{2(|i-m|+|j-n|)},
\end{equation}
we obtain
\[
\|G^F_{mn}\| \le C\varepsilon^{1/2}\ln^{3/2} N.
\]
Since $\varepsilon^{1/2}\ln^{3/2} N$ is bounded for $\varepsilon\in(0,1]$, and $N^{1/2}\ln^{1/2} N\ge 1$, we conclude
\[
\|G^F_{mn}\| \le C N^{1/2}\ln^{1/2} N.
\]
The constant $C$ is independent of $\varepsilon$.
\end{proof}

\begin{Remark}
As in \cite{shallu}, the stability of the (weighted) discrete Green's function depends on the location of the source point. The bounds of Lemmas~\ref{lem:34} and~\ref{lem:36_detailed} are the ones needed for $\varepsilon$-uniform pointwise estimates in the coarse region $\Omega_{00}$ and the $x$-layer region $\Omega_{10}$. If the source point lies in the boundary-layer regions $\Omega_{01}$ or $\Omega_{11}$, then one typically obtains bounds for $\|G^F_{mn}\|$ and $\|G^F_{mn}\|_{1,\varepsilon,F}$ that deteriorate as $\varepsilon\to0$ (reflecting the $O(\sqrt\varepsilon)$ boundary-layer scale), and consequently one cannot expect $\varepsilon$-uniform maximum-norm estimates there.
\end{Remark}
\begin{Remark}
By Lemma~\ref{F(x)} (see also Lemma~\ref{lem:F-bounds}) and the normalization \eqref{I(x)}, the integrating factor satisfies $0<F\le 1$ on $\Omega$. Consequently, the weighted $L^2$-norm is dominated by the standard one, $\|\sqrt{F}\,v\|\le \|v\|$, and hence $\|\sqrt{F}\,v\|\le \|v\|_{1,\varepsilon,F}$. In particular, the Green's-function stability bounds can be stated directly in the weighted norms and do not require an explicit lower bound for $F$.
\end{Remark}
\section{Diffusion and reaction bounds for the pointwise analysis}\label{section4}
This section collects the two quantitative ingredients needed in the discrete Green's-function representation of the pointwise error: bounds for the diffusion term and for the lower-order (reaction) term.

\subsection{Diffusion-term estimates}\label{subsec:diffusion}
We estimate the diffusion contribution that appears in the Green's-function error identity for the self-adjoint formulation \eqref{weak-formulation}. The key quantity is
\begin{equation}\label{eq:diff-term-target}
  \varepsilon\,\bigl(F\nabla(Iu-u),\nabla G^F_{mn}\bigr)_\Omega,
\end{equation}
which we bound by combining (i) local anisotropic interpolation identities on rectangles and (ii) the region-wise stability bounds for the weighted discrete Green's function from Section~\ref{section3}.

\subsubsection{A local rectangle estimate (Lin's identity)}
\begin{lemma}[Lin's identity]\label{lem:lins-identity}
\cite{Tobiska_book}
Let $K\in\mathcal{T}_h$ be a rectangle with sides parallel to the coordinate axes, let $u\in H^3(K)$, and let $Iu$ be the nodal bilinear interpolant of $u$ on $K$. Then, for any bilinear function $v_h$ on $K$, one has
\begin{equation*}
\begin{split}
\int_K F(x)(Iu-u)_x\,(v_h)_x\,\dd x\dd y
&=\int_K F(x)\,u_{xyy}\Bigl(P_K\,(v_h)_x-\tfrac13(P_K^2)'\,(v_h)_{xy}\Bigr)\,\dd x\dd y,\\
\int_K F(x)(Iu-u)_y\,(v_h)_y\,\dd x\dd y
&=\int_K F(x)\,u_{xxy}\Bigl(Q_K\,(v_h)_y-\tfrac13(Q_K^2)'\,(v_h)_{xy}\Bigr)\,\dd x\dd y,
\end{split}
\end{equation*}
where $P_K(y)=\tfrac12\bigl[(y-y_K)^2-(h_y/2)^2\bigr]$, $Q_K(x)=\tfrac12\bigl[(x-x_K)^2-(h_x/2)^2\bigr]$, and $(x_K,y_K)$ is the barycentre of $K$.
\end{lemma}

\subsubsection{From the local identity to usable bounds}
The next result is the form we repeatedly use: it converts the interpolation error in derivatives into higher derivatives of $u$, multiplied by mesh-dependent factors ($h_x^2$ or $h_y^2$).
\begin{theorem}\label{ajeev}
Let $K\in\mathcal{T}_h$ be a rectangle with sides parallel to the coordinate axes, let $u\in H^3(K)$, and let $Iu$ be the nodal bilinear interpolant of $u$ on $K$. Then for any bilinear $v_h$ on $K$,
\begin{equation*}
\begin{split}
\left|\int_K F(x)(Iu-u)_x\,(v_h)_x\,\dd x\dd y\right| &\le C\,h_y^2\,\|F\|_{L^\infty(K)}^{1/2}\,\|u_{xyy}\|_{L^2(K)}\,\|\sqrt{F}(v_h)_x\|_{L^2(K)},\\
\left|\int_K F(x)(Iu-u)_y\,(v_h)_y\,\dd x\dd y\right| &\le C\,h_x^2\,\|F\|_{L^\infty(K)}^{1/2}\,\|u_{xxy}\|_{L^2(K)}\,\|\sqrt{F}(v_h)_y\|_{L^2(K)}.
\end{split}
\end{equation*}
\end{theorem}
\begin{proof} (i)
    Let $J_K = \int_K F(x)(Iu - u)_x (G^F_{mn})_x \,\dd x\dd y$. Using Lin's identity (Lemma~\ref{lem:lins-identity}), we get
    \begin{align*}
        |J_K| &= \left|\int_K F(x)\; u_{xyy} \Big( P_K\, (G^F_{mn})_x -\frac{1}{3} (P_K^2)' \; (G^F_{mn})_{xy}    \Big) \,\dd x\dd y \right| \\
        & \leq \int_K |F(x)|\; |u_{xyy}|\; \underbrace{\left|\Big( P_K\, (G^F_{mn})_x -\frac{1}{3} (P_K^2)' \; (G^F_{mn})_{xy}    \Big)\right|}_{|J_{K,1}|} \,\dd x\dd y \\
        & \leq \int_K |F(x)|\; |u_{xyy}|\; |J_{K,1}| \,\dd x\dd y.
    \end{align*}
Since $F(x)$ is continuous on the compact set $K$, the extreme value theorem guarantees its reaches a maximum on $K$, we replace $|F(x)|$ by its maximum value $\|F(x)\|_{L^\infty(K)}$:
\begin{align}\label{Jk}
    |J_K| & \leq \|F(x)\|_{L^\infty(K)}\int_K  |u_{xyy}|\; |J_{K,1}| \,\dd x\dd y
\end{align}
\textbf{Bounds for $P_{K}$:} The maximum value of $|P_K(y)|$ occurs at $y=y_K$, giving:
\begin{align*}
    |P_{K}(y)| \leq \frac{1}{2} \left( \frac{h_y}{2}\right)^2 = \frac{h_y^2}{8}.
\end{align*}
\textbf{Bounds for $(P_{K}^2)'$:} Using chain rule $(P_{K}^2)'= 2 P_KP'_K$. Since $P'_K(y) = y-y_K$, its maximum is $h_y/2$, giving:
\begin{align*}
    |(P_{K}^2)'| = 2 |P_K|\;|P'_K| \leq 2 \left( \frac{h_y^2}{8}\right)\left( \frac{h_y}{2}\right) =  \frac{h_y^3}{8}.
\end{align*}
\textbf{The mixed derivative term:} For a bilinear function $G^F_{mn}$ on a rectangular $K$, we have an inverse property
\begin{align*}
    |(G^F_{mn})_{xy}| \leq \frac{2}{h_y}\,|(G^F_{mn})_x|_{\max}.
\end{align*}
\textbf{Bounds for $|J_{K,1}|$:} Combining all above bounds:
\begin{align*}
    |J_{K,1}|&=\left|\Big( P_K\, (G^F_{mn})_x -\frac{1}{3} (P_K^2)' \; (G^F_{mn})_{xy}    \Big)\right|\\
    &\leq | P_K\, (G^F_{mn})_x| + \left|\frac{1}{3} (P_K^2)' \; (G^F_{mn})_{xy} \right|\\
    &\leq \frac{h_y^2}{8} |(G^F_{mn})_x| \;+\; \frac{1}{3} \frac{h_y^3}{8}\frac{2}{h_y}|(G^F_{mn})_x|\leq \frac{5}{24}h_y^2\;|(G^F_{mn})_x|.
\end{align*}
To ensure $\varepsilon$-uniformity, we split the weight $F(x) = \sqrt{F(x)}\sqrt{F(x)}$. Substitute $|J_{K,1}|$ in \eqref{Jk} and using the Cauchy-Schwarz inequality, we get:
\begin{equation}
|J_K| \le \frac{5}{24} h_y^2 \int_K \left( \sqrt{F(x)} |u_{xyy}| \right) \left( \sqrt{F(x)} |(G^F_{mn})_x| \right) dxdy.
\end{equation}
By replacing $\sqrt{F(x)}$ in the first factor by its maximum value $\|F\|_{L^\infty(K)}^{1/2}$, we obtain:
\begin{equation}
|J_K| \le C h_y^2 \|F\|_{L^\infty(K)}^{1/2} \|u_{xyy}\|_{L^2(K)} \|\sqrt{F}(G^F_{mn})_x\|_{L^2(K)}.
\end{equation}
It completes the proof.\\
(ii)
    Let $L_K = \int_K F(x)(Iu - u)_y (G^F_{mn})_y \,\dd x\dd y$. Using Lin's identity (Lemma~\ref{lem:lins-identity}),
    \begin{align*}
        |L_K| &= \left|\int_K F(x)\; u_{xxy} \Big( Q_K\, (G^F_{mn})_y -\frac{1}{3} (Q_K^2)' \; (G^F_{mn})_{xy}    \Big) \,\dd x\dd y \right| \\
        & \leq \int_K |F(x)|\; |u_{xxy}|\; \underbrace{\left|\Big( Q_K\, (G^F_{mn})_y -\frac{1}{3} (Q_K^2)' \; (G^F_{mn})_{xy}    \Big)\right|}_{|J_{K,2}|} \,\dd x\dd y \\
        & \leq \int_K |F(x)|\; |u_{xxy}|\; |J_{K,2}| \,\dd x\dd y.
    \end{align*}
Since $F(x)$ is continuous on the compact set $K$, the extreme value theorem guarantees its reaches a maximum on $K$, we replace $|F(x)|$ by its maximum value $\|F(x)\|_{L^\infty(K)}$:
\begin{align}\label{Lk}
    |L_K| & \leq \|F(x)\|_{L^\infty(K)}\int_K  |u_{xxy}|\; |J_{K,2}| \,\dd x\dd y
\end{align}
\textbf{Bounds for $Q_{K}$:} The maximum value of $|Q_K(x)|$ occurs at $x=x_K$, giving:
\begin{align*}
    |Q_{K}(x)| \leq \frac{1}{2} \left( \frac{h_x}{2}\right)^2 = \frac{h_x^2}{8}.
\end{align*}
\textbf{Bounds for $(Q_{K}^2)'$:} Using chain rule $(Q_{K}^2)'= 2 Q_KQ'_K$. Since $Q'_K(x) = x-x_K$, its maximum is $h_x/2$, giving:
\begin{align*}
    |(Q_{K}^2)'| = 2 |Q_K|\;|Q'_K| \leq 2 \left( \frac{h_x^2}{8}\right)\left( \frac{h_x}{2}\right) =  \frac{h_x^3}{8}.
\end{align*}
\textbf{The mixed derivative term:} For a bilinear function $G^F_{mn}$ on a rectangular $K$, we have an inverse property
\begin{align*}
    |(G^F_{mn})_{xy}| \leq \frac{2}{h_x}\,|(G^F_{mn})_y|_{\max}.
\end{align*}
\textbf{Bounds for $|J_{K,2}|$:} Combining all above bounds:
\begin{align*}
    |J_{K,2}|&=\left|\Big( Q_K\, (G^F_{mn})_y -\frac{1}{3} (Q_K^2)' \; (G^F_{mn})_{xy}    \Big)\right|\\
    &\leq | Q_K\, (G^F_{mn})_y| + \left|\frac{1}{3} (Q_K^2)' \; (G^F_{mn})_{xy} \right|\\
    &\leq \frac{h_x^2}{8} |(G^F_{mn})_y| \;+\; \frac{1}{3} \frac{h_x^3}{8}\frac{2}{h_x}|(G^F_{mn})_y|\leq \frac{5}{24}h_x^2\;|(G^F_{mn})_y|.
\end{align*}
Substitute $|J_{K,2}|$ in \eqref{Lk} and apply the weighted Cauchy-Schwarz inequality as in part (i):
\begin{align*}
|L_K| &\le \frac{5}{24} h_x^2 \int_K (\sqrt{F(x)} |u_{xxy}|) (\sqrt{F(x)} |(G^F_{mn})_y|) \, \dd x\dd y\\
&\le C h_x^2 \|F\|_{L^\infty(K)}^{1/2} \|u_{xxy}\|_{L^2(K)} \|\sqrt{F}(G^F_{mn})_y\|_{L^2(K)}.
\end{align*}
This completes the proof.
\end{proof}

\subsection{Scaled interpolation error bounds for layer components}
The diffusion estimates will repeatedly use scaled $L^2$-bounds for derivatives of bilinear interpolation errors of the layer components. The following lemmas (cf.~\cite{shallu}) record the bounds used in the region-wise estimates on the Shishkin mesh.

\begin{lemma}[Interpolation error for the interior layer $L_1$]\label{lem:interp-F1}
Let $I$ denote the nodal bilinear interpolant on the Shishkin mesh and let $L_1$ be the interior-layer component from Hypothesis~\ref{decompositionu}. Then the following scaled estimates hold:
\begin{align*}
\sqrt{\varepsilon}\,\|(L_1-IL_1)_x\|_{\Omega_{00}} &\le C\,N^{-\rho},
&\qquad \sqrt{\varepsilon}\,\|(L_1-IL_1)_y\|_{\Omega_{00}} &\le C\,\varepsilon\,N^{-\rho},\\
\sqrt{\varepsilon}\,\|(L_1-IL_1)_x\|_{\Omega_{01}} &\le C\,\varepsilon^{1/4}(\log N)^{1/2}\,N^{-\rho},
&\qquad \sqrt{\varepsilon}\,\|(L_1-IL_1)_y\|_{\Omega_{01}} &\le C\,\varepsilon^{1/4}(\log N)^{1/2}\,N^{-\rho}.
\end{align*}
\end{lemma}

\begin{lemma}[Interpolation error for the boundary layer $L_2$]\label{lem:interp-F2}
Let $L_2$ be the characteristic boundary-layer component from Hypothesis~\ref{decompositionu}. Then
\begin{align*}
\sqrt{\varepsilon}\,\|(L_2-IL_2)_x\|_{\Omega_{00}} &\le C\,N^{-\rho},
&\qquad \sqrt{\varepsilon}\,\|(L_2-IL_2)_y\|_{\Omega_{00}} &\le C\,\sqrt{\varepsilon}\,N^{-\rho}.
\end{align*}
\end{lemma}

\begin{lemma}[Interpolation error for the corner layer $L_{12}$]\label{lem:interp-F12}
Let $L_{12}$ be the corner-layer component from Hypothesis~\ref{decompositionu}. Then the following scaled bounds hold:
\begin{align*}
\sqrt{\varepsilon}\,\|(L_{12}-IL_{12})_x\|_{\Omega_{00}} &\le C\,N^{-\rho},
&\qquad \sqrt{\varepsilon}\,\|(L_{12}-IL_{12})_y\|_{\Omega_{00}} &\le C\,N^{-\rho},\\
\sqrt{\varepsilon}\,\|(L_{12}-IL_{12})_x\|_{\Omega_{10}} &\le C\,(\log N)^{1/2}\,N^{-\rho},
&\qquad \sqrt{\varepsilon}\,\|(L_{12}-IL_{12})_y\|_{\Omega_{01}} &\le C\,\varepsilon^{3/4}(\log N)^{1/2}\,N^{-\rho}.
\end{align*}
\end{lemma}

\subsection{Region-wise summation on the Shishkin mesh}
Fix a source node $(x_m,y_n)\in\Omega^N$ and let $G^F_{mn}$ be the weighted discrete Green's function from \eqref{eq:green_def}. In view of \eqref{eq:diff-term-target}, the basic quantity to be bounded is
\[
\varepsilon\,(F\nabla(Iu-u),\nabla G^F_{mn})_\Omega
=\varepsilon\,(F(Iu-u)_x,(G^F_{mn})_x)_\Omega+\varepsilon\,(F(Iu-u)_y,(G^F_{mn})_y)_\Omega.
\]
We carry out the estimate on the reduced half-domain $\Omega_+=[0,1]\times[-1,1]$ and use symmetry for $\Omega_-$. As in \cite{shallu}, we split $\Omega_+$ into the four Shishkin subregions
\[
\Omega_+=\Omega_{00}^+\cup\Omega_{10}^+\cup\Omega_{01}^+\cup\Omega_{11}^+,
\]
so that
\begin{align}\label{eq:diff-split-regions}
\varepsilon\,(F\nabla(Iu-u),\nabla G^F_{mn})_{\Omega_+}
&=\sum_{D\in\{\Omega_{00}^+,\Omega_{10}^+,\Omega_{01}^+,\Omega_{11}^+\}}\varepsilon\,(F\nabla(Iu-u),\nabla G^F_{mn})_{D}.
\end{align}
Next, using the decomposition $u=S+L_1+L_2+L_{12}$ from Hypothesis~\ref{decompositionu}, we bound each component contribution separately. On each rectangle $K\subset D$, we apply the local estimate of Theorem~\ref{ajeev} with $v_h=G^F_{mn}$, and then sum over all rectangles $K$ in $D$. In the resulting bounds we use:
\begin{itemize}
\item the region-dependent mesh sizes $h_x,h_y,H_x,H_y$ from Section~\ref{section2},
\item the pointwise/derivative bounds for $S,L_1,L_2,L_{12}$ from Hypothesis~\ref{decompositionu},
\item the scaled interpolation-error estimates from Lemmas~\ref{lem:interp-F1}--\ref{lem:interp-F12}, and
\item the Green's function stability bounds from Lemmas~\ref{lem:34}--\ref{lem:36_detailed}, noting that the final rates depend on whether $(x_m,y_n)\in\Omega_{00}$ or $(x_m,y_n)\in\Omega_{10}$.
\end{itemize}
The next lemmas state the resulting diffusion-term bounds for each component $S,L_1,L_2,L_{12}$.

\begin{lemma} \label{diffusion R} If the source point $(x_m,y_n) \in\Omega_{00}\cup \Omega_{10}$, then $\bigl|\varepsilon (F(x)\nabla(S-IS), \nabla G^F_{mn})\bigr|  \leq \frac{C(\log  N)^{3}}{N}.$
     \end{lemma} 
\begin{proof}
We estimate on the reduced half-domain $\Omega_+$ and argue analogously on $\Omega_-$. We use the Shishkin partition
\[
\Omega_+=\Omega_{00}^+\cup\Omega_{10}^+\cup\Omega_{01}^+\cup\Omega_{11}^+.
\]
For any subregion $D\subset\Omega_+$ we split
\begin{align}\label{eq:R-split}
\bigl|\varepsilon(F\nabla(S-IS),\nabla G^F_{mn})_D\bigr|
&\le \bigl|\varepsilon(F(S-IS)_x,(G^F_{mn})_x)_D\bigr|+\bigl|\varepsilon(F(S-IS)_y,(G^F_{mn})_y)_D\bigr|.
\end{align}
Since $S$ is smooth (Hypothesis~\ref{decompositionu}), we may apply the local rectangle bound of Theorem~\ref{ajeev} on \emph{every} rectangle $K\subset D$. Summing over all $K\subset D$ and using Cauchy--Schwarz gives
\begin{equation}\label{eq:R-D-template}
\bigl|\varepsilon(F\nabla(S-IS),\nabla G^F_{mn})_D\bigr|
\le C\sqrt{\varepsilon}\Bigl(h_{y,D}^2\,\|S_{xyy}\|_{L^2(D)}+h_{x,D}^2\,\|S_{xxy}\|_{L^2(D)}\Bigr)\,\|G^F_{mn}\|_{1,\varepsilon,F},
\end{equation}
where $h_{x,D},h_{y,D}$ are the mesh sizes on $D$. By Hypothesis~\ref{decompositionu}, $|\partial_x^i\partial_y^j S|\le C$ for $i+j\le3$, hence
\begin{equation}\label{eq:R-deriv-L2}
\|S_{xyy}\|_{L^2(D)}\le C|D|^{1/2},\qquad \|S_{xxy}\|_{L^2(D)}\le C|D|^{1/2}.
\end{equation}
Also $\|F\|_{L^\infty(\Omega)}\le 1$ (Lemma~\ref{F(x)}).

Assume first $(x_m,y_n)\in\Omega_{10}$. Then Lemma~\ref{lem:36_detailed} gives $\|G^F_{mn}\|_{1,\varepsilon,F}\le C N^{1/2}(\log N)^{1/2}$. We now estimate \eqref{eq:R-D-template} on each subregion using the mesh sizes from Section~\ref{section2}:
\begin{itemize}
\item On $\Omega_{00}^+$: $h_{x,D}\simeq H_x\simeq N^{-1}$, $h_{y,D}\simeq H_y\simeq N^{-1}$ and $|\Omega_{00}^+|^{1/2}\le C$, so
\[
\bigl|\varepsilon(F\nabla(S-IS),\nabla G^F_{mn})_{\Omega_{00}^+}\bigr|
\le C\sqrt{\varepsilon}\,N^{-2}\,N^{1/2}(\log N)^{1/2}\le C\,\frac{(\log N)^{1/2}}{N^{3/2}}.
\]
\item On $\Omega_{10}^+$: $h_{x,D}=h_x\simeq \lambda_x/N\simeq \varepsilon(\log N)/N$, $h_{y,D}\simeq H_y\simeq N^{-1}$ and $|\Omega_{10}^+|^{1/2}\le C(\lambda_x)^{1/2}\le C(\varepsilon\log N)^{1/2}$, hence
\[
\bigl|\varepsilon(F\nabla(S-IS),\nabla G^F_{mn})_{\Omega_{10}^+}\bigr|
\le C\sqrt{\varepsilon}\Bigl(N^{-2}+(\varepsilon\log N)^2N^{-2}\Bigr)\,(\varepsilon\log N)^{1/2}\,N^{1/2}(\log N)^{1/2}
\le C\,\frac{\varepsilon\,(\log N)^2}{N}.
\]
\item On $\Omega_{01}^+$: $h_{x,D}\simeq H_x\simeq N^{-1}$, $h_{y,D}=h_y\simeq \lambda_y/N\simeq \sqrt{\varepsilon}(\log N)/N$ and $|\Omega_{01}^+|^{1/2}\le C\lambda_y^{1/2}\le C\varepsilon^{1/4}(\log N)^{1/2}$, so
\[
\bigl|\varepsilon(F\nabla(S-IS),\nabla G^F_{mn})_{\Omega_{01}^+}\bigr|
\le C\sqrt{\varepsilon}\Bigl(\varepsilon(\log N)^2N^{-2}+N^{-2}\Bigr)\,\varepsilon^{1/4}(\log N)^{1/2}\,N^{1/2}(\log N)^{1/2}
\le C\,\frac{\varepsilon^{3/4}(\log N)^{3/2}}{N^{3/2}}.
\]
\item On $\Omega_{11}^+$: $h_{x,D}=h_x\simeq \varepsilon(\log N)/N$, $h_{y,D}=h_y\simeq \sqrt{\varepsilon}(\log N)/N$ and $|\Omega_{11}^+|^{1/2}\le C(\lambda_x\lambda_y)^{1/2}\le C\varepsilon^{3/4}(\log N)$, thus
\begin{align*}
    \bigl|\varepsilon(F\nabla(S-IS),\nabla G^F_{mn})_{\Omega_{11}^+}\bigr|
&\le C\sqrt{\varepsilon}\Bigl(\varepsilon(\log N)^2N^{-2}+(\varepsilon\log N)^2N^{-2}\Bigr)\,\varepsilon^{3/4}(\log N)\,N^{1/2}(\log N)^{1/2}\\
&\le C\,\frac{\varepsilon^{9/4}(\log N)^{7/2}}{N^{3/2}}.
\end{align*}
\end{itemize}
Collecting these bounds yields
\[
\bigl|\varepsilon(F\nabla(S-IS),\nabla G^F_{mn})_{\Omega_+}\bigr|\le C\,\frac{(\log N)^3}{N}.
\]

If instead $(x_m,y_n)\in\Omega_{00}$, then Lemma~\ref{lem:34} gives $\|G^F_{mn}\|_{1,\varepsilon,F}\le CN$ and the same argument (with $N^{1/2}(\log N)^{1/2}$ replaced by $N$) yields the same final bound. Finally, repeating the estimates on $\Omega_-$ completes the proof.
\end{proof}

\begin{lemma} \label{diffusion L_1} If the source point $(x_m,y_n)\in\Omega_{00}\cup \Omega_{10}$, then the following estimate holds:
\begin{center}
$|\varepsilon (F(x)\nabla(L_1-IL_1), \nabla G^F_{mn})| \leq C  \frac{(\log  N)^{3}}{N}.$    
\end{center}
\end{lemma} 
\begin{proof}
We estimate on $\Omega_+=[0,1]\times[-1,1]$ and then repeat the same argument on $\Omega_-$. On $\Omega_+$ we use the Shishkin partition
\[
\Omega_+=\Omega_{00}^+\cup\Omega_{10}^+\cup\Omega_{01}^+\cup\Omega_{11}^+.
\]
Using the decomposition $u=S+L_1+L_2+L_{12}$ from Hypothesis~\ref{decompositionu}, we isolate the interior-layer contribution. Analogously to the split used later for $L_2$ in \eqref{eq:F2-split-detailed}, we write
\begin{equation}\label{eq:F1-split-detailed}
\begin{aligned}
\bigl|\varepsilon(F\nabla(L_1-IL_1),\nabla G^F_{mn})_{\Omega_+}\bigr|
&\le \sum_{D\in\{\Omega_{00}^+,\,\Omega_{10}^+,\,\Omega_{01}^+,\,\Omega_{11}^+\}}
\bigl|\varepsilon(F\nabla(L_1-IL_1),\nabla G^F_{mn})_{D}\bigr|.
\end{aligned}
\end{equation}
Hence it suffices to bound the diffusion contributions on each subregion.

\smallskip
\noindent\textit{Regions $\Omega_{00}^+$ and $\Omega_{10}^+$ (elementwise estimate).}
Let $D\in\{\Omega_{00}^+,\Omega_{10}^+\}$. For each rectangle $K\subset D$, apply Theorem~\ref{ajeev} with $u=L_1$ and $v_h=G^F_{mn}$ (and use $\|F\|_{L^\infty(\Omega)}\le1$) to obtain, after summation over $K\subset D$,
\begin{equation}\label{eq:F1-D-template}
\bigl|\varepsilon(F\nabla(L_1-IL_1),\nabla G^F_{mn})_D\bigr|
\le C\sqrt{\varepsilon}\Bigl(h_{y,D}^2\,\|(L_1)_{xyy}\|_{L^2(D)}+h_{x,D}^2\,\|(L_1)_{yxx}\|_{L^2(D)}\Bigr)\,\|G^F_{mn}\|_{1,\varepsilon,F}.
\end{equation}
From Hypothesis~\ref{decompositionu},
\[
|(L_1)_{xyy}|\le C\varepsilon^{-1}e^{-\kappa_1 x/\varepsilon},\qquad |(L_1)_{yxx}|\le C\varepsilon^{-2}e^{-\kappa_1 x/\varepsilon}.
\]
Hence
\begin{equation}\label{eq:F1-deriv-L2}
\|(L_1)_{xyy}\|_{L^2(D)}\le C\varepsilon^{-1}|D|^{1/2}\|e^{-\kappa_1 x/\varepsilon}\|_{L^\infty(D)},
\qquad
\|(L_1)_{yxx}\|_{L^2(D)}\le C\varepsilon^{-2}|D|^{1/2}\|e^{-\kappa_1 x/\varepsilon}\|_{L^\infty(D)}.
\end{equation}
On $\Omega_{00}^+$, Lemma~\ref{Greens in c}(i) gives $\|e^{-\kappa_1 x/\varepsilon}\|_{L^\infty(\Omega_{00}^+)}\le C N^{-\rho}$, while on $\Omega_{10}^+$ we have $\|e^{-\kappa_1 x/\varepsilon}\|_{L^\infty(\Omega_{10}^+)}=1$ (Lemma~\ref{Greens in c}(ii)).
Using the mesh relations from Section~\ref{section2} and the Green's function bounds from Lemma~\ref{lem:36_detailed} (if $(x_m,y_n)\in\Omega_{10}$) or Lemma~\ref{lem:34} (if $(x_m,y_n)\in\Omega_{00}$), we obtain
\begin{equation}\label{eq:F1-Oc-Ofx}
\bigl|\varepsilon(F\nabla(L_1-IL_1),\nabla G^F_{mn})_{\Omega_{00}^+\cup\Omega_{10}^+}\bigr|
\le C\,\frac{(\log N)^3}{N}.
\end{equation}

\smallskip
\noindent\textit{Regions $\Omega_{01}^+$ and $\Omega_{11}^+$ (derivative interpolation bounds).}
Let $D\in\{\Omega_{01}^+,\Omega_{11}^+\}$. Using standard bilinear interpolation estimates in $L^\infty$ for first derivatives,
\begin{align*}
\|(L_1-IL_1)_x\|_{L^\infty(D)} &\le C\bigl(h_{x,D}\|F_{1,xx}\|_{L^\infty(D)}+h_{y,D}\|F_{1,xy}\|_{L^\infty(D)}\bigr),\\
\|(L_1-IL_1)_y\|_{L^\infty(D)} &\le C\bigl(h_{x,D}\|F_{1,xy}\|_{L^\infty(D)}+h_{y,D}\|F_{1,yy}\|_{L^\infty(D)}\bigr).
\end{align*}
By Hypothesis~\ref{decompositionu},
\[
\|F_{1,xx}\|_{L^\infty(D)}\le C\varepsilon^{-2}\|e^{-\kappa_1 x/\varepsilon}\|_{L^\infty(D)},\quad
\|F_{1,xy}\|_{L^\infty(D)}\le C\varepsilon^{-1}\|e^{-\kappa_1 x/\varepsilon}\|_{L^\infty(D)},\quad
\|F_{1,yy}\|_{L^\infty(D)}\le C\|e^{-\kappa_1 x/\varepsilon}\|_{L^\infty(D)}.
 \]
On $\Omega_{01}^+$ we have $\|e^{-\kappa_1 x/\varepsilon}\|_{L^\infty}\le C N^{-\rho}$ (Lemma~\ref{Greens in c}(i)), while on $\Omega_{11}^+$ it equals $1$ (Lemma~\ref{Greens in c}(ii)). Using the     Shishkin mesh widths from Section~\ref{section2}, we obtain
\begin{equation}\label{eq:F1-grad-layer}
\|\nabla(L_1-IL_1)\|_{L^\infty(D)}\le C\,\frac{\log N}{\varepsilon N}\,\|e^{-\kappa_1 x/\varepsilon}\|_{L^\infty(D)}.
\end{equation}
Hence, by Cauchy--Schwarz and $\sqrt{\varepsilon}\,\|\sqrt{F}\nabla G^F_{mn}\|_{L^2(D)}\le \|G^F_{mn}\|_{1,\varepsilon,F}$,
\[
\bigl|\varepsilon(F\nabla(L_1-IL_1),\nabla G^F_{mn})_D\bigr|
\le \sqrt{\varepsilon}\,\|\nabla(L_1-IL_1)\|_{L^\infty(D)}\,|D|^{1/2}\,\|G^F_{mn}\|_{1,\varepsilon,F}.
\]
Using $|\Omega_{01}^+|^{1/2}\le C\lambda_y^{1/2}$, $|\Omega_{11}^+|^{1/2}\le C(\lambda_x\lambda_y)^{1/2}$ and $\lambda_x\sim \varepsilon\log N$, $\lambda_y\sim\sqrt{\varepsilon}\log N$, we obtain
\begin{equation}\label{eq:F1-layer}
\bigl|\varepsilon(F\nabla(L_1-IL_1),\nabla G^F_{mn})_{\Omega_{01}^+\cup\Omega_{11}^+}\bigr|
\le C\,\frac{(\log N)^3}{N}.
\end{equation}

Combining \eqref{eq:F1-Oc-Ofx} and \eqref{eq:F1-layer} yields the desired bound on $\Omega_+$. The same argument on $\Omega_-$ completes the proof.
\end{proof}
\begin{lemma}\label{diffusion L_2}
Assume that the source point $(x_m,y_n)\in \Omega_{00}\cup\Omega_{10}$. Then there exists a constant $C>0$, independent of $\varepsilon$ and $N$, such that
\begin{equation}\label{eq:diffusionF2-claim}
  \bigl|\varepsilon\,(F\nabla(L_2-IL_2),\nabla G^F_{mn})\bigr|\le C\,\frac{(\log N)^{3}}{N}.
\end{equation}
\end{lemma}

\begin{proof}
We estimate on $\Omega_+=[0,1]\times[-1,1]$ and then repeat the same argument on $\Omega_-$. On $\Omega_+$ we use the Shishkin partition
\[
\Omega_+=\Omega_{00}^+\cup\Omega_{10}^+\cup\Omega_{01}^+\cup\Omega_{11}^+.
\]
Proceeding as in Lemma~\ref{diffusion L_1} (with $L_1$ replaced by $L_2$), we write the region-wise split
\begin{equation}\label{eq:F2-split-detailed}
\begin{aligned}
\bigl|\varepsilon(F\nabla(L_2-IL_2),\nabla G^F_{mn})_{\Omega_+}\bigr|
&\le \sum_{D\in\{\Omega_{00}^+,\,\Omega_{10}^+,\,\Omega_{01}^+,\,\Omega_{11}^+\}}
\bigl|\varepsilon(F\nabla(L_2-IL_2),\nabla G^F_{mn})_{D}\bigr|.
\end{aligned}
\end{equation}
Hence it suffices to bound the contributions on each subregion.

\smallskip
\noindent\textit{Regions $\Omega_{00}^+$ and $\Omega_{10}^+$ (elementwise estimate).}
Let $D\in\{\Omega_{00}^+,\Omega_{10}^+\}$. For each rectangle $K\subset D$, apply Theorem~\ref{ajeev} with $u=L_2$ and $v_h=G^F_{mn}$ (and use $\|F\|_{L^\infty(\Omega)}\le1$) to get
\begin{align*}
\bigl|\varepsilon(F(L_2-IL_2)_x,(G^F_{mn})_x)_K\bigr|
&\le C\sqrt{\varepsilon}\,h_{y,K}^2\,\|(L_2)_{xyy}\|_{L^2(K)}\,\|G^F_{mn}\|_{1,\varepsilon,F},\\
\bigl|\varepsilon(F(L_2-IL_2)_y,(G^F_{mn})_y)_K\bigr|
&\le C\sqrt{\varepsilon}\,h_{x,K}^2\,\|(L_2)_{yxx}\|_{L^2(K)}\,\|G^F_{mn}\|_{1,\varepsilon,F}.
\end{align*}
Summing over all $K\subset D$ yields
\begin{equation}\label{eq:F2-D-template}
\bigl|\varepsilon(F\nabla(L_2-IL_2),\nabla G^F_{mn})_D\bigr|
\le C\sqrt{\varepsilon}\Bigl(h_{y,D}^2\,\|(L_2)_{xyy}\|_{L^2(D)}+h_{x,D}^2\,\|(L_2)_{yxx}\|_{L^2(D)}\Bigr)\,\|G^F_{mn}\|_{1,\varepsilon,F}.
\end{equation}
Let $\mathcal{W}(y):=e^{-\sqrt{\kappa_0/\varepsilon}(1+y)}+e^{-\sqrt{\kappa_0/\varepsilon}(1-y)}$. From Hypothesis~\ref{decompositionu},
\[
|(L_2)_{xyy}|\le C\varepsilon^{-1}\mathcal{W}(y),\qquad |(L_2)_{yxx}|\le C\varepsilon^{-1/2}\mathcal{W}(y),
\]
so
\[
\|(L_2)_{xyy}\|_{L^2(D)}\le C\varepsilon^{-1}|D|^{1/2}\|\mathcal{W}\|_{L^\infty(D)},
\qquad
\|(L_2)_{yxx}\|_{L^2(D)}\le C\varepsilon^{-1/2}|D|^{1/2}\|\mathcal{W}\|_{L^\infty(D)}.
\]
On $\Omega_{00}^+\cup\Omega_{10}^+$ we have $\|\mathcal{W}\|_{L^\infty}\le CN^{-\rho}$ by Lemma~\ref{Greens in c}(iii). Inserting these bounds into \eqref{eq:F2-D-template}, using the mesh sizes in Section~\ref{section2} and the Green's function stability bound $\|G^F_{mn}\|_{1,\varepsilon,F}\le C N^{1/2}(\log N)^{1/2}$ when $(x_m,y_n)\in\Omega_{10}$ (Lemma~\ref{lem:36_detailed}) and $\|G^F_{mn}\|_{1,\varepsilon,F}\le CN$ when $(x_m,y_n)\in\Omega_{00}$ (Lemma~\ref{lem:34}), gives
\begin{equation}\label{eq:F2-Oc-Ofx-clean}
\bigl|\varepsilon(F\nabla(L_2-IL_2),\nabla G^F_{mn})_{\Omega_{00}^+\cup\Omega_{10}^+}\bigr|\le C\,\frac{(\log N)^3}{N}.
\end{equation}

\smallskip
\noindent\textit{Regions $\Omega_{01}^+$ and $\Omega_{11}^+$ (derivative interpolation bounds).}
Let $D\in\{\Omega_{01}^+,\Omega_{11}^+\}$. We use standard bilinear interpolation bounds in $L^\infty$ for first derivatives:
\begin{align*}
\|(L_2-IL_2)_x\|_{L^\infty(D)} &\le C\bigl(h_{x,D}\|F_{2,xx}\|_{L^\infty(D)}+h_{y,D}\|F_{2,xy}\|_{L^\infty(D)}\bigr),\\
\|(L_2-IL_2)_y\|_{L^\infty(D)} &\le C\bigl(h_{x,D}\|F_{2,xy}\|_{L^\infty(D)}+h_{y,D}\|F_{2,yy}\|_{L^\infty(D)}\bigr).
\end{align*}
On these strips, Lemma~\ref{Greens in c}(iv) implies $\|\mathcal{W}\|_{L^\infty(D)}\le 2$, and Hypothesis~\ref{decompositionu} yields
\[
\|F_{2,xx}\|_{L^\infty(D)}\le C,\qquad \|F_{2,xy}\|_{L^\infty(D)}\le C\varepsilon^{-1/2},\qquad \|F_{2,yy}\|_{L^\infty(D)}\le C\varepsilon^{-1}.
\]
With the Shishkin mesh widths from Section~\ref{section2}, this gives
\begin{equation}\label{eq:F2-grad-layer-clean}
\|\nabla(L_2-IL_2)\|_{L^\infty(D)}\le C\,\frac{\log N}{\sqrt{\varepsilon}\,N}.
\end{equation}
Therefore, by Cauchy--Schwarz and the bound $\sqrt{\varepsilon}\,\|\sqrt{F}\nabla G^F_{mn}\|_{L^2(D)}\le \|G^F_{mn}\|_{1,\varepsilon,F}$,
\begin{align*}
\bigl|\varepsilon(F\nabla(L_2-IL_2),\nabla G^F_{mn})_D\bigr|
&\le \sqrt{\varepsilon}\,\|\nabla(L_2-IL_2)\|_{L^\infty(D)}\,|D|^{1/2}\,\|G^F_{mn}\|_{1,\varepsilon,F}\\
&\le C\,\frac{\log N}{N}\,|D|^{1/2}\,\|G^F_{mn}\|_{1,\varepsilon,F}.
\end{align*}
Since $|\Omega_{01}^+|^{1/2}\le C\lambda_y^{1/2}$ and $|\Omega_{11}^+|^{1/2}\le C(\lambda_x\lambda_y)^{1/2}$ with $\lambda_x\sim\varepsilon\log N$ and $\lambda_y\sim\sqrt{\varepsilon}\log N$, we obtain
\begin{equation}\label{eq:F2-layer-clean}
\bigl|\varepsilon(F\nabla(L_2-IL_2),\nabla G^F_{mn})_{\Omega_{01}^+\cup\Omega_{11}^+}\bigr|
\le C\,\frac{(\log N)^3}{N}.
\end{equation}

Combining \eqref{eq:F2-Oc-Ofx-clean} and \eqref{eq:F2-layer-clean} yields the desired bound on $\Omega_+$. The same argument on $\Omega_-$ gives \eqref{eq:diffusionF2-claim}.
\end{proof}
\begin{lemma} \label{diffusion L_12}
     If the source point $(x_m,y_n)\in\Omega_{00}\cup \Omega_{10}$, then the following estimate hold
         $$|\varepsilon (F(x)\nabla(L_{12}-IL_{12}), \nabla G^F_{mn})| \leq C  \frac{(\log  N)^{7/2}}{N}.$$\label{L_12}
     \end{lemma}
\begin{proof}
We estimate on the reduced half-domain $\Omega_+$ and argue identically on $\Omega_-$. Assume first that the source point $(x_m,y_n)\in\Omega_{10}$. Then, by Lemma~\ref{lem:36_detailed},
\begin{equation}\label{eq:G-energy-Ofx-F12}
\|G^F_{mn}\|_{1,\varepsilon,F}\le C N^{1/2}(\log N)^{1/2}.
\end{equation}
Decompose
\[
\Omega_+=\Omega_{00}^+\cup\Omega_{10}^+\cup\Omega_{01}^+\cup\Omega_{11}^+.
\]

\noindent\textit{Contributions on $\Omega_{00}^+\cup\Omega_{10}^+$.}
Let $D\in\{\Omega_{00}^+,\Omega_{10}^+\}$. On $D$ we use the elementwise estimate of Theorem~\ref{ajeev} (and then sum over all rectangles $K\subset D$):
\begin{align}
\bigl|\varepsilon(F(L_{12}-IL_{12})_x,(G^F_{mn})_x)_D\bigr|
&\le C\,\sqrt{\varepsilon}\,h_{y,D}^2\,\|F\|_{L^\infty(D)}^{1/2}\,\|(L_{12})_{xyy}\|_{L^2(D)}\,\|G^F_{mn}\|_{1,\varepsilon,F},\label{eq:F12-coarse-x}\\
\bigl|\varepsilon(F(L_{12}-IL_{12})_y,(G^F_{mn})_y)_D\bigr|
&\le C\,\sqrt{\varepsilon}\,h_{x,D}^2\,\|F\|_{L^\infty(D)}^{1/2}\,\|(L_{12})_{xxy}\|_{L^2(D)}\,\|G^F_{mn}\|_{1,\varepsilon,F}.
\label{eq:F12-coarse-y}
\end{align}
Since $F\le 1$ (Lemma~\ref{F(x)}), it remains to bound the $L^2$ norms of the third derivatives of $L_{12}$. On $\Omega_{00}^+\cup\Omega_{10}^+$ we have $|y|\le 1-\lambda_y$, and therefore the boundary-layer factor in Hypothesis~\ref{decompositionu} satisfies
\[
\exp\Bigl(-\sqrt{\tfrac{\kappa_0}{\varepsilon}}(1+y)\Bigr)+\exp\Bigl(-\sqrt{\tfrac{\kappa_0}{\varepsilon}}(1-y)\Bigr)\le C N^{-\rho}
\qquad\text{(Lemma~\ref{Greens in c}).}
\]
Using Hypothesis~\ref{decompositionu} with $(i,j)=(1,2)$ and $(i,j)=(2,1)$ we obtain
\begin{equation}\label{eq:F12-thirdder-coarse}
\|(L_{12})_{xyy}\|_{L^2(D)}\le C\,\varepsilon^{-2}\,|D|^{1/2},
\qquad
\|(L_{12})_{xxy}\|_{L^2(D)}\le C\,\varepsilon^{-5/2}\,|D|^{1/2}.
\end{equation}
If $D=\Omega_{10}^+$, then $h_{x,D}=h_x=2\lambda_x/N$, $h_{y,D}=H_y\simeq N^{-1}$ and $|\Omega_{10}^+|^{1/2}\le C(\lambda_x)^{1/2}\le C(\varepsilon\log N)^{1/2}$. Substituting these relations into \eqref{eq:F12-coarse-x}--\eqref{eq:F12-coarse-y} and using \eqref{eq:G-energy-Ofx-F12} yields
\begin{equation}\label{eq:F12-Ofx-piece}
\bigl|\varepsilon(F\nabla(L_{12}-IL_{12}),\nabla G^F_{mn})_{\Omega_{10}^+}\bigr|
\le C\,\frac{(\log N)^{7/2}}{N}.
\end{equation}
If $D=\Omega_{00}^+$, then $h_{x,D}=H_x\simeq N^{-1}$, $h_{y,D}=H_y\simeq N^{-1}$ and $|\Omega_{00}^+|^{1/2}\le C$, hence the same substitution in \eqref{eq:F12-coarse-x}--\eqref{eq:F12-coarse-y} gives
\begin{equation}\label{eq:F12-Oc-piece}
\bigl|\varepsilon(F\nabla(L_{12}-IL_{12}),\nabla G^F_{mn})_{\Omega_{00}^+}\bigr|
\le C\,\frac{(\log N)^{7/2}}{N}.
\end{equation}

\medskip
\noindent\textit{Contributions on $\Omega_{01}^+\cup\Omega_{11}^+$.}
Let $D\in\{\Omega_{01}^+,\Omega_{11}^+\}$. On these boundary-layer strips we estimate $\nabla(L_{12}-IL_{12})$ in $L^\infty$ using standard derivative interpolation bounds. For any rectangle $K\subset D$,
\begin{align}
\|(L_{12}-IL_{12})_x\|_{L^\infty(K)} &\le C\Bigl(h_{x,K}\,\|(L_{12})_{xx}\|_{L^\infty(K)}+h_{y,K}\,\|(L_{12})_{xy}\|_{L^\infty(K)}\Bigr),\label{eq:F12-der-int-x}\\
\|(L_{12}-IL_{12})_y\|_{L^\infty(K)} &\le C\Bigl(h_{x,K}\,\|(L_{12})_{xy}\|_{L^\infty(K)}+h_{y,K}\,\|(L_{12})_{yy}\|_{L^\infty(K)}\Bigr).
\label{eq:F12-der-int-y}
\end{align}
Using Hypothesis~\ref{decompositionu} and Lemma~\ref{Greens in c} gives on $D$ the bounds
\[
\|(L_{12})_{xx}\|_{L^\infty(D)}\le C\varepsilon^{-2},\qquad
\|(L_{12})_{xy}\|_{L^\infty(D)}\le C\varepsilon^{-3/2},\qquad
\|(L_{12})_{yy}\|_{L^\infty(D)}\le C\varepsilon^{-1}.
\]
Since $h_{x,K}\lesssim N^{-1}$ and $h_{y,K}=h_y\simeq \lambda_y/N\simeq \sqrt{\varepsilon\log N}/N$ on $\Omega_{01}^+\cup\Omega_{11}^+$, \eqref{eq:F12-der-int-x}--\eqref{eq:F12-der-int-y} imply
\begin{equation}\label{eq:F12-grad-layer}
\|(L_{12}-IL_{12})_x\|_{L^\infty(D)}+\|(L_{12}-IL_{12})_y\|_{L^\infty(D)}
\le C\,\frac{\varepsilon^{-1}}{N}\,\sqrt{\varepsilon\log N}.
\end{equation}
Therefore, using Cauchy--Schwarz and $F\le 1$,
\begin{align}
\bigl|\varepsilon(F(L_{12}-IL_{12})_x,(G^F_{mn})_x)_D\bigr|
&\le \sqrt{\varepsilon}\,\|(L_{12}-IL_{12})_x\|_{L^\infty(D)}\,|D|^{1/2}\,\|G^F_{mn}\|_{1,\varepsilon,F},\label{eq:F12-layer-piece-x}\\
\bigl|\varepsilon(F(L_{12}-IL_{12})_y,(G^F_{mn})_y)_D\bigr|
&\le \sqrt{\varepsilon}\,\|(L_{12}-IL_{12})_y\|_{L^\infty(D)}\,|D|^{1/2}\,\|G^F_{mn}\|_{1,\varepsilon,F}.
\label{eq:F12-layer-piece-y}
\end{align}
Since $|\Omega_{01}^+|^{1/2}\le C\lambda_y^{1/2}$ and $|\Omega_{11}^+|^{1/2}\le C(\lambda_x\lambda_y)^{1/2}$, \eqref{eq:F12-grad-layer} and \eqref{eq:G-energy-Ofx-F12} yield
\begin{equation}\label{eq:F12-layer-total}
\bigl|\varepsilon(F\nabla(L_{12}-IL_{12}),\nabla G^F_{mn})_{\Omega_{01}^+\cup\Omega_{11}^+}\bigr|
\le C\,\frac{(\log N)^3}{N}.
\end{equation}

Combining \eqref{eq:F12-Ofx-piece}--\eqref{eq:F12-layer-total} gives the required estimate on $\Omega_+$ when $(x_m,y_n)\in\Omega_{10}$. The bound on $\Omega_-$ follows by symmetry.

If instead $(x_m,y_n)\in\Omega_{00}$, Lemma~\ref{lem:34} gives $\|G^F_{mn}\|_{1,\varepsilon,F}\le CN$, and repeating the above region-wise argument gives the same final bound. Hence
\[
\bigl|\varepsilon(F\nabla(L_{12}-IL_{12}),\nabla G^F_{mn})\bigr|
\le C\,\frac{(\log N)^{7/2}}{N}
\qquad\forall\,(x_m,y_n)\in\Omega_{00}\cup\Omega_{10}.
\]
\end{proof} 

\subsection{Reaction-term estimates}\label{subsec:reaction}
We bound the lower-order (reaction) contribution in the Green's-function error identity,
\[
\bigl|(cF(Iu-u),G^F_{mn})_\Omega\bigr|,
\]
which complements the diffusion bounds from Subsection~\ref{subsec:diffusion}. Following \cite{shallu}, we combine interpolation bounds for $u-Iu$ with stability estimates for $G^F_{mn}$ and carry out the estimate region-wise on the Shishkin partition.

\begin{theorem}[{\cite{Sun94}}]\label{thm:interpolation}
Assume that $Iu$ represents the bilinear interpolation of $u$ on the Shishkin-type mesh. The interpolation error satisfies
\begin{center}
$\|u-Iu\|_{L^\infty(\Omega_f)}\le CN^{-2}(\log N)^2,\qquad \|u-Iu\|_{L^\infty(\Omega_{00})}\le CN^{-2}.$
\end{center}
\end{theorem}

\begin{lemma}\label{reaction full}
The following estimates hold:
\begin{enumerate}
\item[(i)] If $(x_m,y_n)\in \Omega_{10}$, then
$\bigl|(cF(Iu-u),G^F_{mn})\bigr| \le C\,\dfrac{(\log N)^{7/2}}{N^{3/2}}$.
\item[(ii)] If $(x_m,y_n)\in \Omega_{00}$, then
$\bigl|(cF(Iu-u),G^F_{mn})\bigr| \le C\,\dfrac{(\log N)^{3}}{N}$.
\end{enumerate}
\end{lemma}
\begin{proof}
We estimate on $\Omega_+$ and then argue identically on $\Omega_-$. Using the Shishkin partition
\[
\Omega_+=\Omega_{00}^+\cup\Omega_{10}^+\cup\Omega_{01}^+\cup\Omega_{11}^+,
\]
we write, for any subregion $D\subset\Omega_+$,
\begin{equation}\label{eq:reaction-D-template}
\bigl|(cF(Iu-u),G^F_{mn})_D\bigr|\le \|c\|_{L^\infty(\Omega)}\,\|F\|_{L^\infty(\Omega)}\,\|Iu-u\|_{L^\infty(D)}\,|D|^{1/2}\,\|G^F_{mn}\|.
\end{equation}
Since $0<F\le 1$ (Lemma~\ref{F(x)}), it remains to combine the interpolation bounds from Theorem~\ref{thm:interpolation}, the region sizes, and the $L^2$-stability bounds for $G^F_{mn}$.

\smallskip
\noindent\textit{Case (i): $(x_m,y_n)\in\Omega_{10}$.}
By Corollary~\ref{lem:36_detailed} (i.e. Lemma~\ref{lem:36_detailed} together with $\|v\|\le \|v\|_{1,\varepsilon,F}$),
\begin{equation}\label{eq:G-L2-Ofx}
\|G^F_{mn}\|\le C\,N^{1/2}(\log N)^{1/2}.
\end{equation}
Moreover, $\|Iu-u\|_{L^\infty(D)}\le CN^{-2}(\log N)^2$ on $D\subset\Omega_f$ and $\|Iu-u\|_{L^\infty(\Omega_{00})}\le CN^{-2}$ (Theorem~\ref{thm:interpolation}). Using
\[
|\Omega^+_{10}|^{1/2}\le C\lambda_x^{1/2},\qquad |\Omega^+_{01}|^{1/2}\le C\lambda_y^{1/2},\qquad |\Omega^+_{11}|^{1/2}\le C(\lambda_x\lambda_y)^{1/2},\qquad |\Omega^+_{00}|^{1/2}\le C,
\]
with $\lambda_x\sim \varepsilon\log N$ and $\lambda_y\sim\sqrt{\varepsilon}\log N$, and inserting these into \eqref{eq:reaction-D-template} with \eqref{eq:G-L2-Ofx} gives
\[
\bigl|(cF(Iu-u),G^F_{mn})_{\Omega^+_{10}\cup\Omega^+_{01}\cup\Omega^+_{11}}\bigr|
\le C\,N^{-2}(\log N)^2\,\bigl(\lambda_x^{1/2}+\lambda_y^{1/2}+(\lambda_x\lambda_y)^{1/2}\bigr)\,N^{1/2}(\log N)^{1/2}
\le C\,\frac{(\log N)^{7/2}}{N^{3/2}},
\]
and similarly
\[
\bigl|(cF(Iu-u),G^F_{mn})_{\Omega^+_{00}}\bigr|\le C\,N^{-2}\,N^{1/2}(\log N)^{1/2}\le C\,\frac{(\log N)^{1/2}}{N^{3/2}}.
\]
Combining the four subregion contributions yields (i) on $\Omega_+$. The same estimate holds on $\Omega_-$.

\smallskip
\noindent\textit{Case (ii): $(x_m,y_n)\in\Omega_{00}$.}
Now Lemma~\ref{lem:34} implies $\|G^F_{mn}\|\le \|G^F_{mn}\|_{1,\varepsilon,F}\le CN$. Using \eqref{eq:reaction-D-template} and Theorem~\ref{thm:interpolation}, we obtain
\[
\bigl|(cF(Iu-u),G^F_{mn})\bigr|\le C\Bigl(N^{-2}(\log N)^2+N^{-2}\Bigr)\,N\le C\,\frac{(\log N)^3}{N}.
\]
This proves the lemma.
\end{proof}
\section{Main result: pointwise error bound}\label{section6}
In this section we combine the weighted discrete Green's function bounds from Section~\ref{section3} with the diffusion and reaction estimates from Section~\ref{section4} to obtain a nodal (pointwise) error estimate. The argument follows the discrete-Green's-function template used for turning-line problems with discontinuous convection, but it is adapted to our self-adjoint (integrating-factor) formulation: the convection term is absorbed into the positive weight $F(x)$, and the final error identity contains only weighted diffusion and reaction contributions.

\begin{theorem}[Pointwise bound in $\Omega_{00}\cup\Omega_{10}$]\label{main theorem}
Let $u_h\in S_h$ be the Galerkin solution of \eqref{eq:simplified-problem} in the self-adjoint form \eqref{weak-formulation}, and let $(x_m,y_n)\in\Omega_{00}\cup\Omega_{10}$ be a mesh node. Then
\begin{equation*}
  |(u-u_h)(x_m,y_n)|\le C\,\frac{(\log N)^{7/2}}{N}.
\end{equation*}
\end{theorem}

\begin{proof}
Let $Iu\in S_h$ denote the nodal bilinear interpolant. Since $(x_m,y_n)$ is a mesh node, we have $u(x_m,y_n)=Iu(x_m,y_n)$ and hence
\begin{equation}\label{eq:s6-nodal-split}
  (u-u_h)(x_m,y_n)=(Iu-u_h)(x_m,y_n).
\end{equation}

Let $G^F_{mn}\in S_h$ be the weighted discrete Green's function associated with $B_F(\cdot,\cdot)$ (cf.~\eqref{eq:green-def}--\eqref{eq:green-def-2}). By definition,
\begin{equation}\label{eq:s6-green-id}
  B_F(v_h,G^F_{mn})=\delta^F_{mn}(v_h)=F(x_m)\,v_h(x_m,y_n)\qquad\forall v_h\in S_h.
\end{equation}
Taking $v_h=Iu-u_h$ in \eqref{eq:s6-green-id} and using \eqref{eq:s6-nodal-split} yields
\begin{equation}\label{eq:s6-rep}
  (u-u_h)(x_m,y_n)=\frac{1}{F(x_m)}\,B_F(Iu-u_h,G^F_{mn}).
\end{equation}
Galerkin orthogonality for $B_F$ gives $B_F(u-u_h,v_h)=0$ for all $v_h\in S_h$, and in particular for $v_h=G^F_{mn}$. Therefore,
\begin{equation}\label{eq:s6-rep-2}
  B_F(Iu-u_h,G^F_{mn})=B_F(Iu-u,G^F_{mn}).
\end{equation}
Consequently,
\begin{equation}\label{eq:s6-rep-3}
  (u-u_h)(x_m,y_n)=\frac{1}{F(x_m)}\Bigl[\varepsilon\,(F\nabla(Iu-u),\nabla G^F_{mn})+\bigl(cF(Iu-u),G^F_{mn}\bigr)\Bigr].
\end{equation}
Since $F>0$ and $\|F\|_{L^\infty(\Omega)}\le 1$ (Section~\ref{section3}), we absorb $1/F(x_m)$ into the generic constant $C$.

Using the decomposition from Hypothesis~\ref{decompositionu}, $u=S+L_1+L_2+L_{12}$, we split
\begin{align}\label{eq:s6-diff-split}
\bigl|\varepsilon(F\nabla(Iu-u),\nabla G^F_{mn})\bigr|
&\le \bigl|\varepsilon(F\nabla(IS-S),\nabla G^F_{mn})\bigr|
 + \bigl|\varepsilon(F\nabla(IL_1-L_1),\nabla G^F_{mn})\bigr|\nonumber\\
&\quad+ \bigl|\varepsilon(F\nabla(IL_2-L_2),\nabla G^F_{mn})\bigr|
 + \bigl|\varepsilon(F\nabla(IL_{12}-L_{12}),\nabla G^F_{mn})\bigr|.
\end{align}
Lemmas~\ref{diffusion R}--\ref{diffusion L_12} therefore yield
\begin{equation}\label{final diffusion}
  \bigl|\varepsilon(F\nabla(Iu-u),\nabla G^F_{mn})\bigr|\le C\,\frac{(\log N)^{7/2}}{N}.
\end{equation}

Moreover, Lemma~\ref{reaction full} gives, again for $(x_m,y_n)\in\Omega_{00}\cup\Omega_{10}$,
\begin{equation}\label{final reaction}
  \bigl|\bigl(cF(Iu-u),G^F_{mn}\bigr)\bigr|\le C\,\frac{(\log N)^{7/2}}{N}.
\end{equation}

Insert \eqref{final diffusion} and \eqref{final reaction} into \eqref{eq:s6-rep-3} to obtain the stated bound.
\end{proof}

\begin{Remark}
The estimate in Theorem~\ref{main theorem} is $\varepsilon$-robust: the constant $C$ is independent of $\varepsilon$, and the only additional factors are logarithmic in $N$. Such logarithmic factors are typical in pointwise analyses based on discrete Green's functions on layer-adapted meshes.

Compared with the discontinuous-convection analysis in the reference paper, the integrating-factor reformulation used here eliminates the explicit convection term from the variational form. The remaining source of logarithmic factors is the coexistence of the interior layer near $x=0$ and the parabolic boundary layers near $y=\pm1$, which forces anisotropic mesh transitions and region-wise estimates.
\end{Remark}

\section{Numerical experiments}\label{section-6}
In this section, we present numerical experiments that validate the theoretical pointwise estimate in Theorem~\ref{main theorem}. Since the analysis is proved for source points in $\Omega_{00}\cup\Omega_{10}$, we focus on the interior $x$-layer subregion $\Omega_{10}$ and report maximum-norm errors and experimental convergence rates there. The computations illustrate the expected near-$\varepsilon$-uniform behavior and confirm that the proposed layer-adapted discretization resolves both the turning-line interior layer and the characteristic boundary layers.
\subsection{Computational Framework}
We investigate the practical performance of the method for several perturbation parameters $\varepsilon$ and mesh sizes $N$, with an emphasis on pointwise accuracy in $\Omega_{10}\cup\Omega_{00}$. For each $(\varepsilon,N)$, we build the tensor-product Shishkin mesh from Section~\ref{section2} using the transition parameters $\lambda_x$ and $\lambda_y$, and compute the rectangular finite element approximation $u^N\in S_h$ on the full domain $\Omega$ with homogeneous Dirichlet data. Dirichlet conditions are imposed by selecting basis functions that vanish on $\partial\Omega$, and the stiffness matrix is assembled element-wise from the diffusion, convection, and reaction contributions in the bilinear form $B(\cdot,\cdot)$.

Theorem~\ref{main theorem} suggests near-$\varepsilon$-uniform pointwise behavior for source points in $\Omega_{10}\cup\Omega_{00}$, and the experiments below are designed to test this prediction. We do not include corresponding pointwise error studies in $\Omega_{01}$ and $\Omega_{11}$, where $O(\sqrt\varepsilon)$ boundary layers near $y=\pm1$ lead to weaker (non-uniform) discrete Green's function bounds as $\varepsilon\to0$.

To estimate experimental orders of convergence, computations are repeated on the refined Shishkin meshes with $2N$ and $4N$ subintervals per coordinate direction.

When an exact solution $u$ is available (manufactured-solution tests such as Example~\ref{example1}), for $D\in\{\Omega_{10},\Omega_{00}\}$ we define
\begin{equation*}
E_{\varepsilon}^{N}(D):=\|u-u^{N}\|_{L^{\infty}(D)},\qquad
C_{\varepsilon}^{N}(D):=\log_2\!\left(\frac{E_{\varepsilon}^{N}(D)}{E_{\varepsilon}^{2N}(D)}\right).
\end{equation*}

For tests without a known exact solution (Example~\ref{example7_1}), we use the \emph{double-mesh principle}: we approximate the true error by
\begin{equation*}
e_{\varepsilon}^{N}(D):=\|u^{N}-u^{2N}\|_{L^{\infty}(D)},\qquad
C_{\varepsilon}^{N}(D):=\log_2\!\left(\frac{e_{\varepsilon}^{N}(D)}{e_{\varepsilon}^{2N}(D)}\right),
\end{equation*}
where the $L^\infty$-norm is evaluated by taking the maximum over mesh vertices in $D$.
\begin{example}\label{example7_1}
We consider the self-adjoint representation of the turning-point convection--diffusion--reaction problem
\begin{equation}\label{eq:tp_selfadj_ex71}
\begin{split}
-\nabla\cdot\bigl(\varepsilon F(x)\nabla u\bigr) + F(x)(x^2+y^2)u
&= F(x)\,\frac{x+y}{1+x^2+y^2}, \quad \text{in } \Omega,\\
u(x,y) &= 0, \quad \text{on } \partial\Omega,
\end{split}
\end{equation}
where the integrating factor $F(x)$ is defined by
\[
F(x) = \exp\left(-\frac{1}{\varepsilon}\int_0^x \operatorname{sgn}(s)\,e^{s^2}\,ds\right).
\]
\end{example}

\begin{example}\label{example1}
We consider the self-adjoint representation of the turning-point convection--diffusion--reaction equation
\begin{equation}\label{eq}
\begin{split}
-\nabla\cdot\bigl(\varepsilon F(x)\nabla u\bigr) + F(x)u &= F(x) f(x,y), \quad \text{in } \Omega,\\
 u(x,y) &= 0, \quad \text{on } \partial\Omega,
\end{split}
\end{equation}
where $\varepsilon\in(0,1]$ is the singular perturbation parameter, $F(x)$ is a strictly positive integrating factor, and $f(x,y)$ is a (given) forcing function. To absorb the first-order convection term $-\operatorname{sign}(x)(1+x^2)u_x$ into the divergence operator, we define
\begin{equation*}
F(x)=\exp\!\left(\frac{1}{\varepsilon}\left(|x|+\frac{|x|^3}{3}-\frac{4}{3}\right)\right).
\end{equation*}
For the numerical validation, we prescribe the manufactured exact solution
\begin{equation*}
 u(x,y)=g_x(x)\,g_y(y),
\end{equation*}
with
\begin{equation*}
 g_x(x)=\tanh\!\left(\frac{x}{\varepsilon}\right)-x\tanh\!\left(\frac{1}{\varepsilon}\right),
 \qquad
 g_y(y)=1-\frac{\cosh\!\left(y/\sqrt{\varepsilon}\right)}{\cosh\!\left(1/\sqrt{\varepsilon}\right)}.
\end{equation*}
Note that $g_x(\pm1)=0$ and $g_y(\pm1)=0$, hence $u=0$ on $\partial\Omega$. Moreover, $g_x$ is continuous across $x=0$ while its derivative exhibits a steep transition over a width $O(\varepsilon)$, and $g_y$ is essentially flat in the interior with boundary layers of thickness $O(\sqrt{\varepsilon})$ near $y=\pm1$. The forcing function $f(x,y)$ is then chosen so that $u$ satisfies \eqref{eq}.
\end{example}

\begin{figure}[!htbp]
\centering
\begin{subfigure}[t]{0.47\textwidth}
\centering
\includegraphics[width=\linewidth]{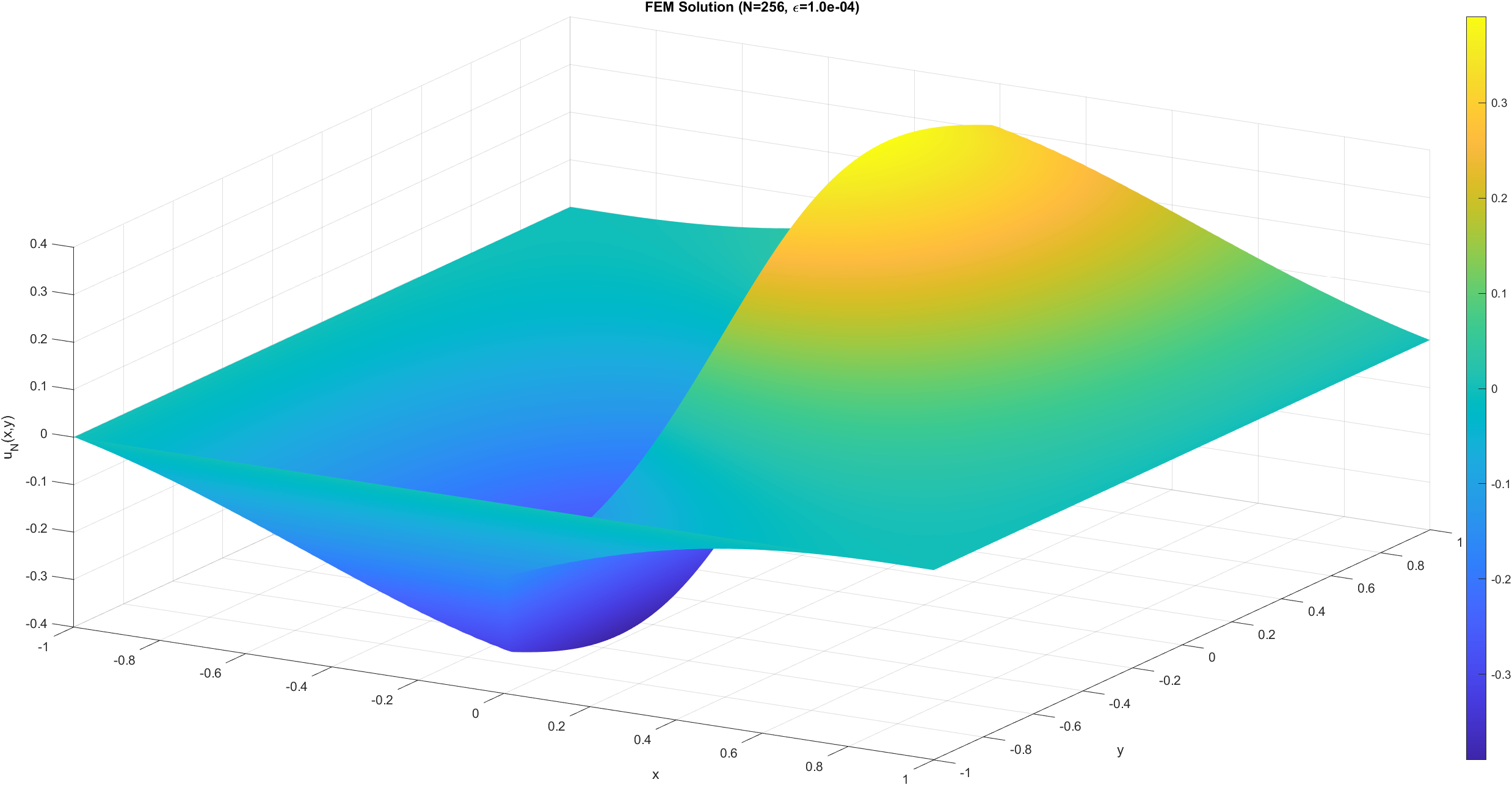}
\caption{Finite element solution/mesh plot.}
\label{fig:selfexam71_femplot}
\end{subfigure}\hfill
\begin{subfigure}[t]{0.47\textwidth}
\centering
\includegraphics[width=\linewidth]{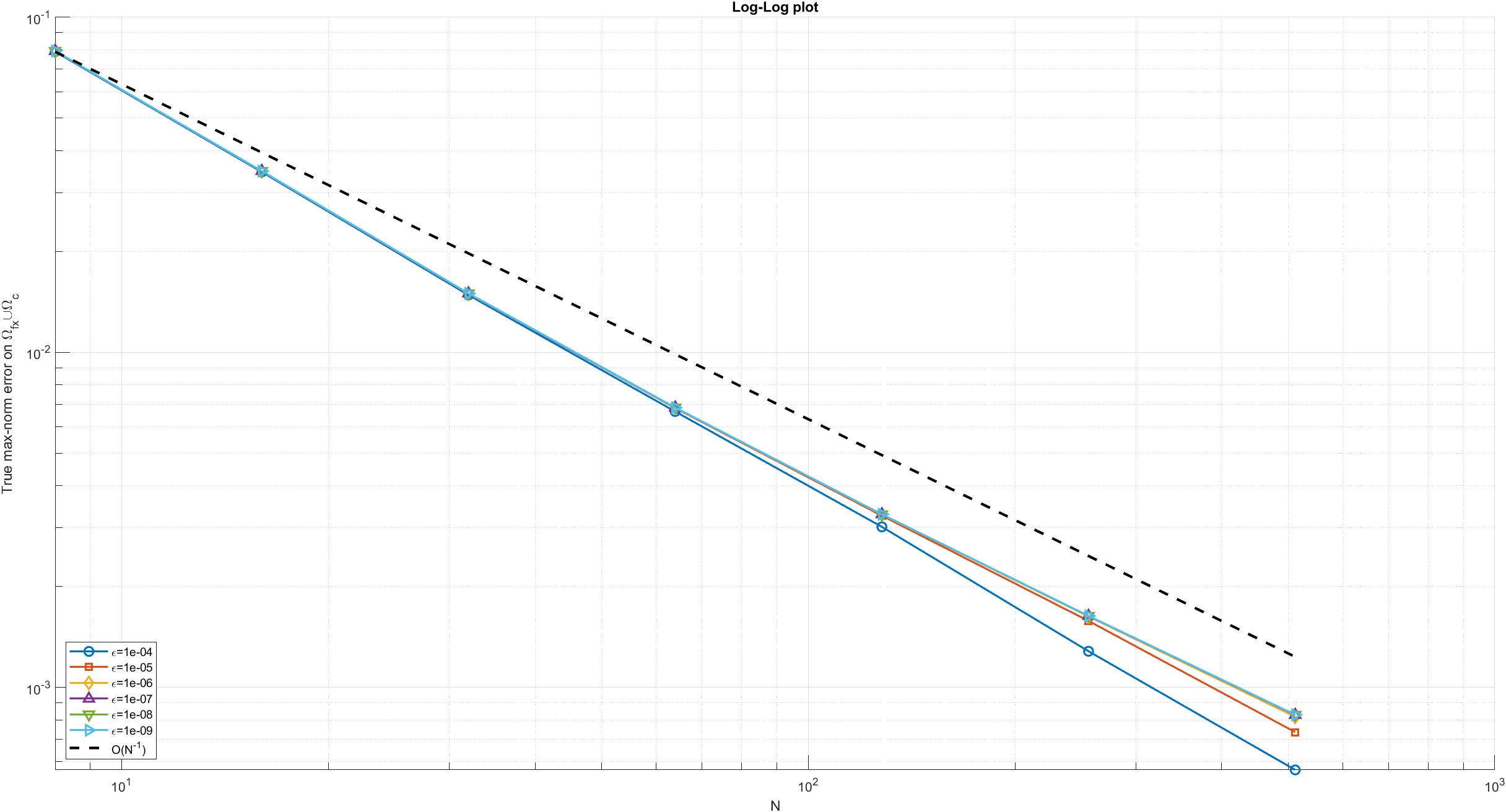}
\caption{Log--log convergence history.}
\label{fig:selfexam71_loglog}
\end{subfigure}
\caption{Representative plots for Example~\ref{example7_1}.}
\label{fig:selfexam71_plots}
\end{figure}

\begin{figure}[!htbp]
\centering
\begin{subfigure}[t]{0.47\textwidth}
\centering
\includegraphics[width=\linewidth]{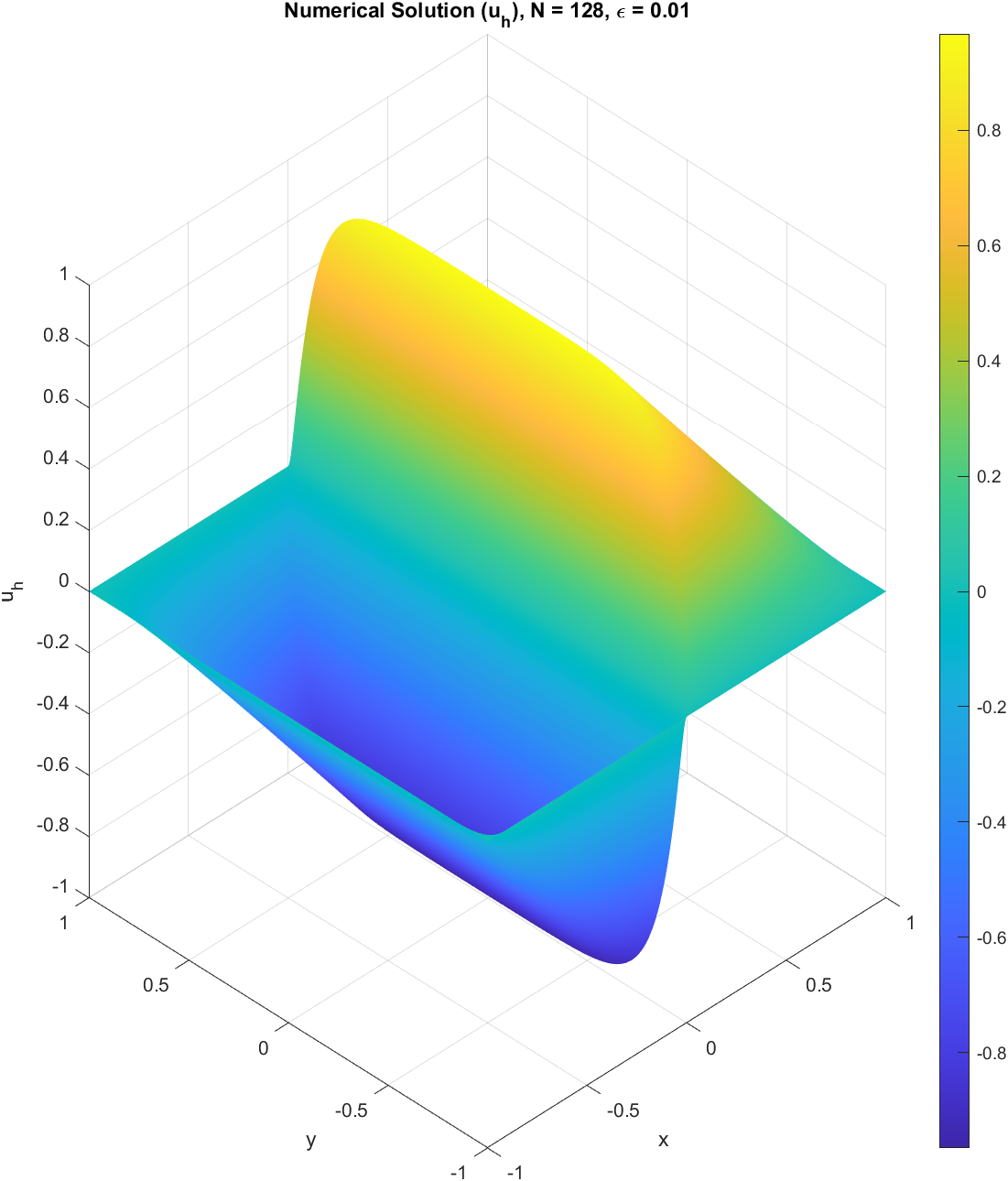}
\caption{Numerical solution.}
\label{fig:selfadj_sol}
\end{subfigure}\hfill
\begin{subfigure}[t]{0.47\textwidth}
\centering
\includegraphics[width=\linewidth]{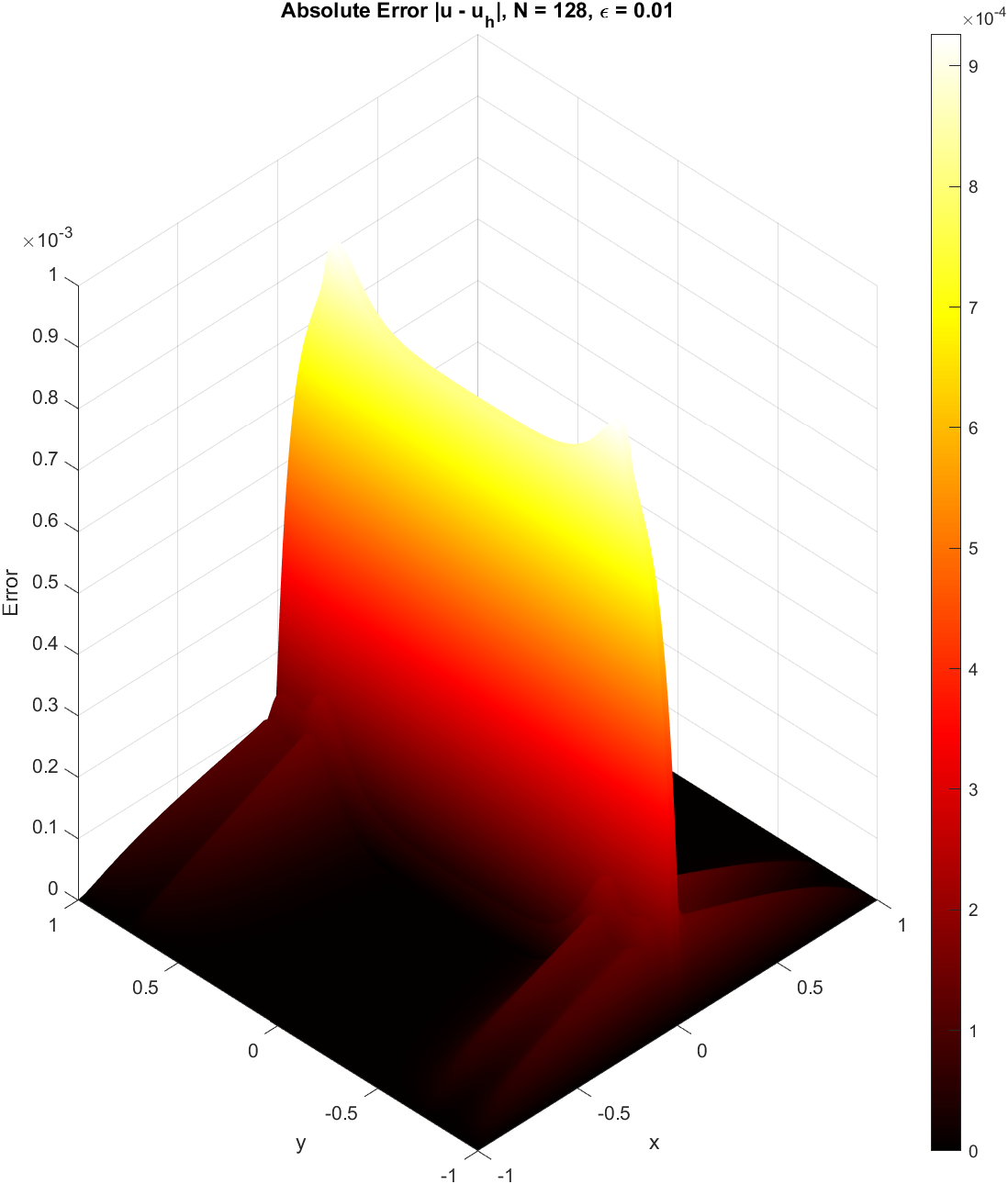}
\caption{Absolute error.}
\label{fig:selfadj_err}
\end{subfigure}\\[0.5em]
\begin{subfigure}[t]{0.47\textwidth}
\centering
\includegraphics[width=\linewidth]{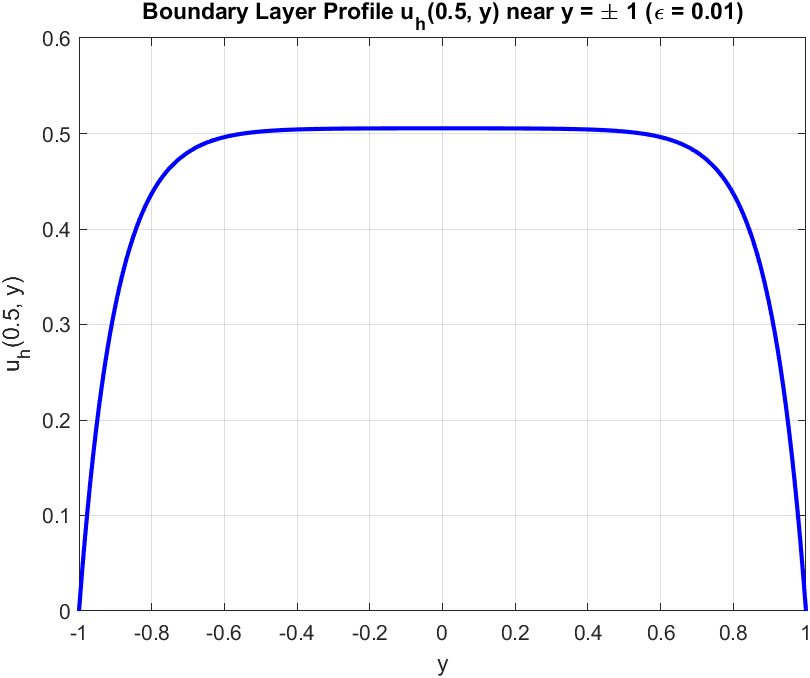}
\caption{Boundary layer profile (near $y=\pm1$).}
\label{fig:selfadj_blayer}
\end{subfigure}\hfill
\begin{subfigure}[t]{0.47\textwidth}
\centering
\includegraphics[width=\linewidth]{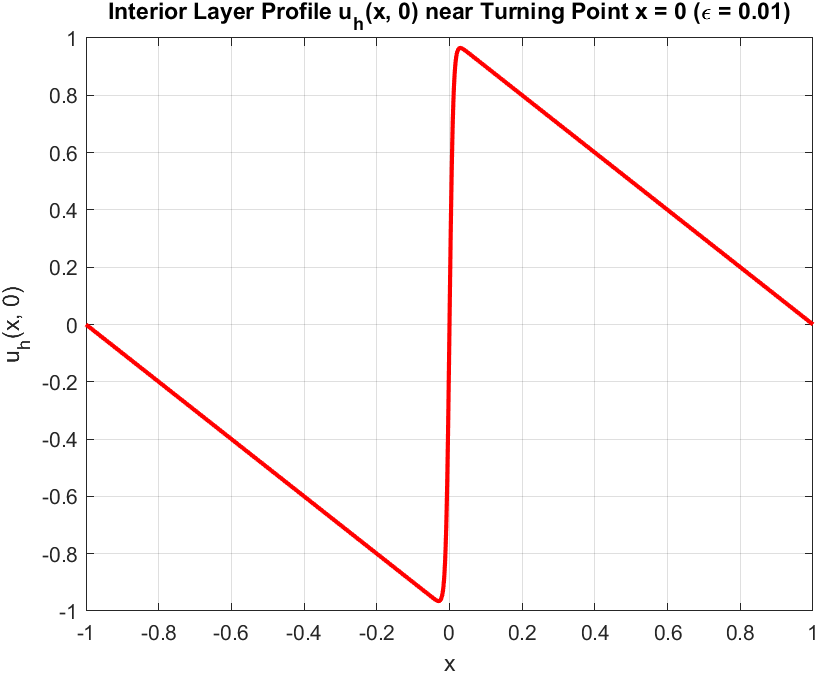}
\caption{Interior layer profile (near $x=0$).}
\label{fig:selfadj_intlayer}
\end{subfigure}\\[0.5em]
\begin{subfigure}[t]{0.47\textwidth}
\centering
\includegraphics[width=\linewidth]{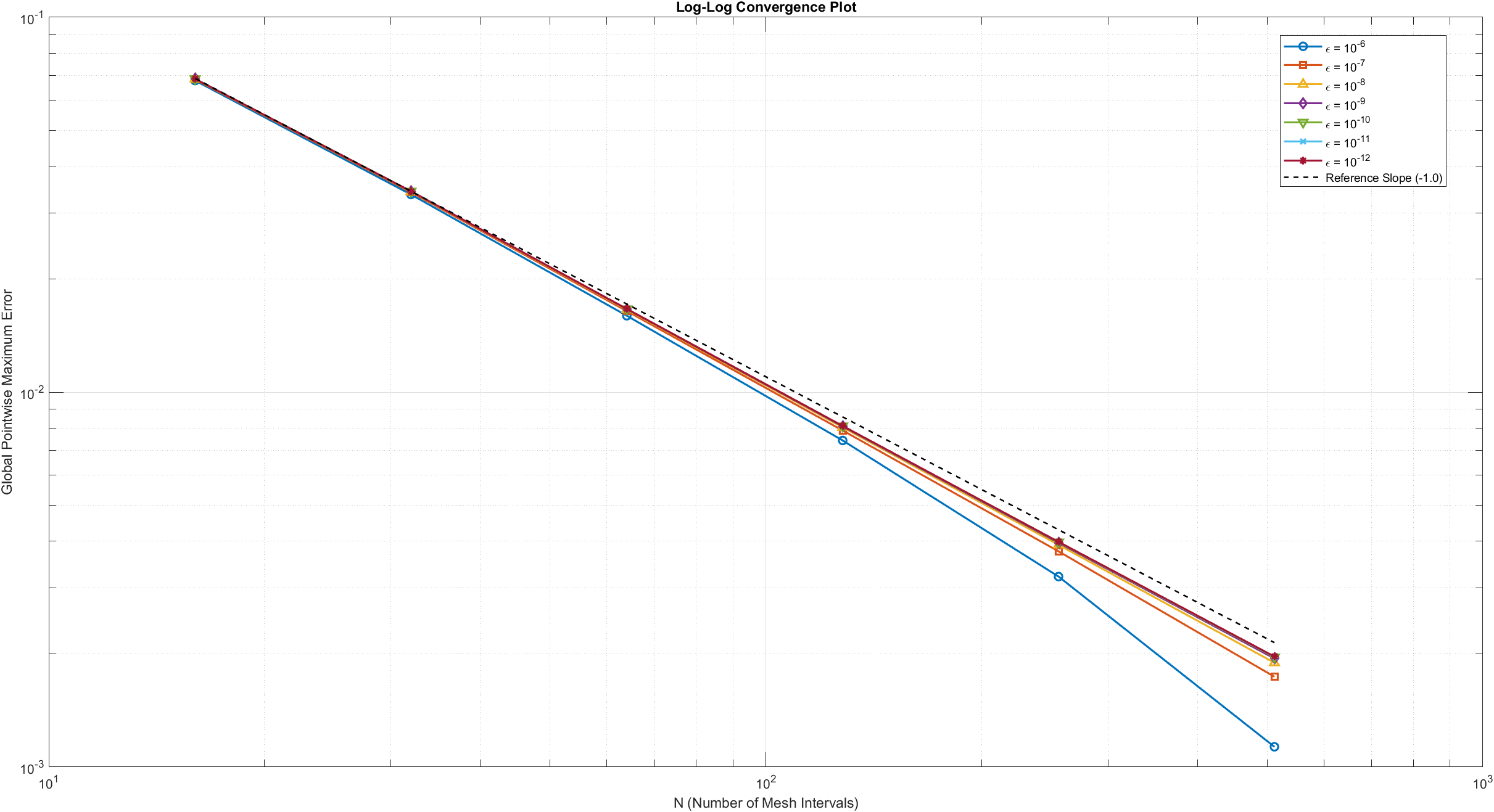}
\caption{Log--log convergence history.}
\label{fig:selfadj_conv}
\end{subfigure}
\caption{Representative plots for the self-adjoint formulation: numerical solution, error, convergence, and layer profiles.}
\label{fig:selfadjoint_plots}
\end{figure}

\begin{table}[ht!]
\centering
\caption{Example~\ref{example7_1}: maximum pointwise error $E_{\varepsilon}^{N}(\Omega_{00}\cup\Omega_{10})$ for several values of $\varepsilon$ and $N$.}
\label{tab:selfexam71_global_max_error}
\small
\begin{tabular}{|c|ccccccc|}
\hline
$\varepsilon\,\backslash\, N$ & $8$ & $16$ & $32$ & $64$ & $128$ & $256$ & $512$\\
\hline
$10^{-4}$ & 7.897E-02 & 3.455E-02 & 1.483E-02 & 6.661E-03 & 3.015E-03 & 1.282E-03 & 5.673E-04\\
$10^{-5}$ & 7.925E-02 & 3.473E-02 & 1.497E-02 & 6.821E-03 & 3.255E-03 & 1.579E-03 & 7.353E-04\\
$10^{-6}$ & 7.932E-02 & 3.476E-02 & 1.499E-02 & 6.840E-03 & 3.283E-03 & 1.629E-03 & 8.173E-04\\
$10^{-7}$ & 7.934E-02 & 3.477E-02 & 1.500E-02 & 6.842E-03 & 3.286E-03 & 1.634E-03 & 8.276E-04\\
$10^{-8}$ & 7.934E-02 & 3.478E-02 & 1.500E-02 & 6.843E-03 & 3.286E-03 & 1.635E-03 & 8.286E-04\\
$10^{-9}$ & 7.935E-02 & 3.478E-02 & 1.500E-02 & 6.843E-03 & 3.286E-03 & 1.635E-03 & 8.287E-04\\
\hline
\end{tabular}
\end{table}

\begin{table}[ht!]
\centering
\caption{Example~\ref{example7_1}: experimental orders of convergence $C_{\varepsilon}^{N}(\Omega_{00}\cup\Omega_{10})$ corresponding to Table~\ref{tab:selfexam71_global_max_error}.}
\label{tab:selfexam71_rates}
\small
\begin{tabular}{|c|cccccc|}
\hline
$\varepsilon$ & $8\to 16$ & $16\to 32$ & $32\to 64$ & $64\to 128$ & $128\to 256$ & $256\to 512$\\
\hline
$10^{-4}$ & 1.1927 & 1.2201 & 1.1548 & 1.1436 & 1.2336 & 1.1763\\
$10^{-5}$ & 1.1904 & 1.2139 & 1.1340 & 1.0672 & 1.0437 & 1.1027\\
$10^{-6}$ & 1.1900 & 1.2133 & 1.1323 & 1.0589 & 1.0112 & 0.9949\\
$10^{-7}$ & 1.1900 & 1.2132 & 1.1322 & 1.0582 & 1.0078 & 0.9816\\
$10^{-8}$ & 1.1899 & 1.2132 & 1.1323 & 1.0581 & 1.0075 & 0.9802\\
$10^{-9}$ & 1.1899 & 1.2132 & 1.1323 & 1.0581 & 1.0075 & 0.9801\\
\hline
\end{tabular}
\end{table}

\begin{table}[ht!]
\centering
\caption{Example~\ref{example1}: maximum pointwise error $E_{\varepsilon}^{N}(\Omega_{00}\cup\Omega_{10})$ for several values of $\varepsilon$ and $N$.}
\label{tab:global_max_error}
\small
\begin{tabular}{|c|cccccc|}
\hline
$\varepsilon\,\backslash\, N$ & $16$ & $32$ & $64$ & $128$ & $256$ & $512$\\
\hline
$10^{-6}$  & 6.7777E-02 & 3.3670E-02 & 1.5988E-02 & 7.4309E-03 & 3.2208E-03 & 1.1320E-03\\
$10^{-7}$  & 6.8276E-02 & 3.4134E-02 & 1.6450E-02 & 7.9004E-03 & 3.7602E-03 & 1.7409E-03\\
$10^{-8}$  & 6.8435E-02 & 3.4283E-02 & 1.6605E-02 & 8.0536E-03 & 3.9133E-03 & 1.8971E-03\\
$10^{-9}$  & 6.8485E-02 & 3.4330E-02 & 1.6654E-02 & 8.1028E-03 & 3.9636E-03 & 1.9477E-03\\
$10^{-10}$ & 6.8501E-02 & 3.4345E-02 & 1.6670E-02 & 8.1185E-03 & 3.9797E-03 & 1.9641E-03\\
$10^{-11}$ & 6.8506E-02 & 3.4349E-02 & 1.6675E-02 & 8.1234E-03 & 3.9848E-03 & 1.9693E-03\\
$10^{-12}$ & 6.8508E-02 & 3.4351E-02 & 1.6676E-02 & 8.1250E-03 & 3.9865E-03 & 1.9710E-03\\
\hline
\end{tabular}
\end{table}

\begin{table}[ht!]
\centering
\caption{Example~\ref{example1}: experimental orders of convergence $C_{\varepsilon}^{N}(\Omega_{00}\cup\Omega_{10})$ corresponding to Table~\ref{tab:global_max_error}.}
\label{tab:global_rates}
\small
\begin{tabular}{|c|ccccc|}
\hline
$\varepsilon$ & $16\to 32$ & $32\to 64$ & $64\to 128$ & $128\to 256$ & $256\to 512$\\
\hline
$10^{-6}$  & 1.0093 & 1.0745 & 1.1053 & 1.2061 & 1.5085\\
$10^{-7}$  & 1.0002 & 1.0531 & 1.0581 & 1.0711 & 1.1110\\
$10^{-8}$  & 0.9973 & 1.0459 & 1.0439 & 1.0413 & 1.0446\\
$10^{-9}$  & 0.9963 & 1.0436 & 1.0394 & 1.0316 & 1.0251\\
$10^{-10}$ & 0.9960 & 1.0428 & 1.0380 & 1.0285 & 1.0188\\
$10^{-11}$ & 0.9959 & 1.0426 & 1.0375 & 1.0276 & 1.0168\\
$10^{-12}$ & 0.9959 & 1.0425 & 1.0374 & 1.0273 & 1.0162\\
\hline
\end{tabular}
\end{table}

\subsection{Validation}
We report the global pointwise maximum errors and the corresponding experimental orders of convergence (EOC), computed from successive mesh refinements, for the numerical tests in Examples~\ref{example1} and~\ref{example7_1}.

For Example~\ref{example1}, the error and EOC data are summarized in Tables~\ref{tab:global_max_error} and~\ref{tab:global_rates}, and representative solution/error and layer profiles are shown in Figure~\ref{fig:selfadjoint_plots}. For Example~\ref{example7_1}, the corresponding results are reported in Tables~\ref{tab:selfexam71_global_max_error} and~\ref{tab:selfexam71_rates}, with representative plots collected in Figure~\ref{fig:selfexam71_plots}.

Overall, the observed rates are close to first order across a wide range of perturbation parameters. For instance, in Table~\ref{tab:global_rates} the EOC values for $\varepsilon\in\{10^{-8},\dots,10^{-12}\}$ remain very close to $1$ over successive refinements (typically within a few percent), indicating that the layer-adapted discretization resolves both the interior layer near $x=0$ and the boundary layers near $y=\pm 1$.

\section{Conclusions}
We study a two-dimensional singularly perturbed convection--diffusion problem where the convection coefficient has a jump discontinuity and changes sign at $x=0$. This removes a single global transport direction, creates an interior layer aligned with the $y$-axis, and produces characteristic boundary layers near $y=\pm1$. The discontinuity at the internal interface complicates standard non-symmetric discrete Green's function estimates. Moreover, monotonicity tools such as discrete maximum principles and barrier functions typically fail for standard Galerkin methods on strongly anisotropic Shishkin meshes.

To overcome these obstructions, we employed an integrating-factor transformation that converts the operator into an equivalent self-adjoint, weighted diffusion problem in divergence form. The resulting symmetric bilinear form enables a discrete Green's function stability analysis in weighted energy norms and yields near-parameter-uniform pointwise (maximum-norm) error bounds for mesh points in $\Omega_{00}\cup\Omega_{10}$, with linear convergence $O(N^{-1})$ up to logarithmic factors. Numerical experiments based on the double-mesh principle confirm the predicted behavior and demonstrate that the computed solutions resolve both the interior turning-line layer and the characteristic boundary layers near $y=\pm1$.

Several extensions are of interest. A natural next step is to develop equally sharp pointwise bounds for source points in the characteristic regions $\Omega_{01}$ and the corner region $\Omega_{11}$, where the $O(\sqrt\varepsilon)$ layer scaling and stronger anisotropy require additional localization tools. Further topics include extending the approach to nonconservative convection fields (where a global scalar integrating factor is unavailable), to higher-order elements and adaptive meshes, and to time-dependent or nonlinear interface problems with discontinuous convection.
\nocite{*}
\bibliographystyle{abbrvnat}
\bibliography{references}

\end{document}